\documentclass[a4paper,11pt]{amsart}
\usepackage{amsmath,amsthm,amssymb}
\usepackage[latin1]{inputenc}
\usepackage[T1]{fontenc}
\usepackage[all]{xy}
\usepackage{mathrsfs}
\usepackage[colorlinks=true,linkcolor=blue,pagebackref,breaklinks]{hyperref}
\usepackage{todonotes}

\usepackage{dsfont}
\usepackage{mathabx}
\usepackage[hmargin={1.25in,1.25in},vmargin={1.5in,1.5in}]{geometry}

\theoremstyle{definition}
\newtheorem{ex}[equation]{Example}
\newtheorem{rem}[equation]{Remark}
\newtheorem{defn}[equation]{Definition}
\newtheorem{defn-lem}[equation]{Definition-Lemma}

\newtheorem*{rem*}{Remark}

\newtheorem{thm}{Theorem}[section]
\newtheorem{prop}{Proposition}[section]
\newtheorem{df}{Definition}[section]
\newtheorem{lem}{Lemma}[section]
\newtheorem{cor}{Corollary}[section]

\newtheorem{hyp}{Hypothesis}[section]
\newtheorem{conj}{Conjecture}[section]

\newenvironment{dem}{\paragraph{Proof}}
{\begin{flushright}$\Box$\end{flushright}}

\newcommand{\N}{\mathbb{N}}
\newcommand{\Z}{\mathbb{Z}}
\newcommand{\Q}{\mathbb{Q}}
\newcommand{\C}{\mathbb{C}}
\newcommand{\Ss}{\mathbb{S}}
\newcommand{\R}{\mathbb{R}}

\newcommand{\F}{\mathbb{F}}

\newcommand{\AF}{\mathbb{A}_{F}}

\newcommand{\AQ}{\mathbb{A}_{\mathbb{Q}}}

\newcommand{\lieG}{\mathfrak{g}}
\newcommand{\lieK}{\mathfrak{k}}

\newcommand{\lieT}{\mathfrak{t}}

\def\Qbar{\overline{\Q}}
\def\C{\mathbb CC}

\def\EE{\mathcal E}
\def\cF{\mathcal F}

\def\W{\mathcal W}

\def\hra{\hookrightarrow}
\def\ra{\rightarrow}
\def\A{\mathbb A}
\def\g{\mathfrak g}

\def\q{\mathfrak q}

\def\O{\mathcal O}
\def\h{\mathfrak h}

\def\k{\mathfrak k}
\def\p{\mathfrak p}

\def\<{\langle}
\def\>{\rangle}

\def\R{\mathbb R}
\def\N{\mathbb N}
\def\Z{\mathbb Z}
\def\A{\mathbb A}
\def\Q{\mathbb Q}
\def\C{\mathbb C}
\def\F{\mathbb F}

\def\K{\mathcal K}

\def\cm{F}
\def\tr{F^{+}}
\def\Acm{\mathbb{A}_{F}}

\def\Atr{\mathbb{A}_{F^{+}}}
\def\Atrf{\mathbb{A}_{F^{+},f}}

\makeatletter 
\@addtoreset{equation}{section}
\makeatother  

\title{Factorization of global arithmetic automorphic periods on unitary groups}
\author{Jie LIN}

\begin{document}
\thanks{ J.L. was supported by the European Research Council under the European Community's Seventh Framework Programme (FP7/2007-2013) / ERC Grant agreement no. 290766 (AAMOT)}
\maketitle

\begin{abstract}

In this paper, we prove that the arithmetic automorphic periods for $\operatorname{GL}_{n}$ over a CM field factorize through the infinite places. Such a factorization is predicted by the Langlands correspondence and generalizes a conjecture of Shimura in 1983 \cite{shimura83}. The result is a crucial step in the proof of Deligne's conjecture on critical values for Rankin-Selberg L-functions over CM fields in \cite{GHLR26}, and \cite{GHL25} by reducing the relevant period calculations to individual archimedean places.
\end{abstract}

\tableofcontents

\section*{Introduction}

\text{}

\subsubsection{Deligne's conjecture and the factorization}

The conjecture of Deligne generalizes the fact that the special values of the Riemann zeta function satisfy the relation that $\zeta(2n)\sim (2\pi i)^{2n}$ for all positive integers $n$ where for two complex numbers $x$ and $y$, we write $x\sim y$, if $y=0$, or if $y\neq 0$ and $x/y$ is an algebraic number.\\

More generally, let  $\mathcal{M}$ be a motive over $\Q$ with coefficients in a number field (c.f. \cite{deligne79}). If a condition on the Hodge type of $\mathcal{M}$ is satisfied, Deligne constructed two complex numbers $c^{+}(\mathcal{M})$ and $c^{-}(\mathcal{M})$, defined as determinants of certain comparison isomorphisms between certain quotients of de Rham realizations and certain eigenspaces of the Betti realizations (c.f. section \ref{motivic}). He also defined two explicit integers $n^{+}$ and $n^{-}$ as dimensions of certain cohomological spaces.\\

\begin{conj}(\textbf{of Deligne}) \label{conjecture de Deligne}
If an integer $m$ is critical for $\mathcal{M}$, i.e., if both $L_{\infty}(s,\mathcal{M})$ and $L_{\infty}(1-s,\check{\mathcal{M}})$ are holomorphic at $s=m$, then
\begin{equation}
L(m,\mathcal{M}) \sim (2\pi i)^{mn^{\epsilon}}c^{\epsilon}(\mathcal{M})
\end{equation}
where $\epsilon$ is the sign of $(-1)^{m}$.
\end{conj}

We remark that Deligne's conjecture considers not only one critical value, but also its Galois twists. For simplicity, we don't consider the Galois twist in detail in the introduction. The paper proves relations which are equivariant under the action of $\operatorname{Aut}(\C/F^{\mathrm{Gal}})$, where $F^{\mathrm{Gal}}$ is the Galois closure of the base field $F$.\\

This conjecture seems still difficult to attack despite the crazy development of AI (date 25 Dec. 2026). For over 30 years, we have been trying to prove the above conjecture for motives attached to automorphic representations appearing in the coherent cohomology of unitary or similitude-unitary Shimura varieties over CM fields (c.f. \cite{harris97}, \cite{guerbperiods}, \cite{linorsay}, \cite{harrislin}, \cite{harrisunitaryshimura}, \cite{guerberofflin}, \cite{GHL25}, and \cite{GHLR26}).\\

We have used various methods in these papers. The calculations in these papers become extremely difficult when the base field contains more than one archimedean place. We first explain why this restriction arises.\\

Let $F$ be the base CM field and $F^{+}$ be its maximal totally real subfield. Let $\Pi$ be a cohomological conjugate self-dual cuspidal automorphic representation of $\operatorname{GL}_{n}(\Acm)$. Let $\Sigma$ be a fixed CM type of $F$. We use $I$ to denote the signature of a unitary group of rank $n$ with respect to the extension $F/F^{+}$, i.e., $I$ is a map from $\Sigma$ to $\{0,1,\cdots,n\}$. We assume that $\Pi^{\vee}$ descends by base change to a \textbf{cute} antiholomorphic representation (c.f. section \ref{cute}) of a unitary group of signature $I$ for any $I$. We can then define the automorphic periods $P^{(I)}(\Pi)$ attached to $\Pi$, some refinement of Deligne's periods. \\

In a couple of cases, these periods can be directly related to special values of $L$-functions. In more general cases, our methods involve constructions of auxiliary representations, and many local constructions through individual archimedean places arise. However, the periods $P^{(I)}(\Pi)$ are defined through global signatures which make the formulas extremely difficult to simplify.\\

On the other hand, in the motivic setting, the motive attached to $\Pi$ is a motive over $F$. We restrict it to $\Q$. The comparison isomorphism splits automatically over archimedean places. Consequently, the global periods can be factorized as products of local periods through each place (c.f. \cite{harrislin}). It is then natural to predict the following conjecture:\\

\begin{conj}\label{conjmain}
For each $\imath\in \Sigma$ and each $0\leq i\leq n$, there exists an $\operatorname{Aut}(\C)$-family of non-zero complex numbers $(P^{(i)}({}^\sigma \Pi,\imath))_{\sigma \in Aut(\C)}$ such that 

\begin{equation}\label{conjmainformula}
P^{(I)}(\Pi) \sim \prod\limits_{\imath\in\Sigma}P^{(I(\imath))}(\Pi,\imath)
\text{ for all }I=(I_\imath)_{\imath \in\Sigma}\in \{0,1,\cdots,n\}^{\Sigma}.
\end{equation} 
  \end{conj}  
  
  As before, here we state a weaker version of the main conjecture. The conjecture in the main context specifies the number fields where the ratio of the two sides should lie, and considers the full Galois twists (c.f. Conjecture \ref{factorization conjecture}).\\

The main result of the current paper is to prove this conjecture under the Galois twist of $\operatorname{Aut}(\C/F^{\mathrm{Gal}})$. This allows us to carry out the relevant period calculations place by place and work directly on the CM case in the papers \cite{GHL25} and \cite{GHLR26}, where we prove Deligne's conjecture for Rankin-Selberg $L$-functions of representations as in this paper (c.f. section \ref{sectionaap}) over CM fields under regularity conditions.\\

More precisely, we prove in this paper that:

\begin{thm}
  Let $\Pi$ be a cohomological conjugate self-dual cuspidal automorphic representation of $\operatorname{GL}_{n}(\Acm)$ for $n\geq 4$, which satisfies Hypothesis \ref{descent} if $n$ is even. \\
  
If $\Pi$ is $2$-regular, or if $\Pi$ satisfies Hypothesis \ref{nonvanishing1}, then there exist $\operatorname{Aut}(\C)$-families $(P^{(i)}({}^{\sigma} \Pi,\imath))_{\sigma\in Aut(\C)}$ of non-zero complex numbers for all $1\leq i\leq n-1$, $\imath\in\Sigma$ such that 
\begin{equation}
P^{(I)}(\Pi) \sim_{E(\Pi)} \prod\limits_{\imath\in\Sigma}P^{(I(\imath))}(\Pi,\imath)
\end{equation} for all $I=(I(\imath))_{\imath \in\Sigma}\in \{1,2,\cdots,n-1\}^{\Sigma}$.
Moreover, the relation is equivariant under the action of $\operatorname{Aut}(\C/F^{\mathrm{Gal}})$.
 \end{thm}

\begin{thm}
 Let $\Pi$ be a cohomological conjugate self-dual cuspidal automorphic representation of $\operatorname{GL}_{n}(\Acm)$, which satisfies Hypothesis \ref{descent} if $n$ is even. \\
 
If $\Pi$ is $5$-regular, or if $\Pi$ is $1$-regular and satisfies Hypothesis \ref{nonvanishing2}, then there exist $\operatorname{Aut}(\C)$-families $(P^{(i)}({}^{\sigma} \Pi,\imath))_{\sigma\in Aut(\C)}$ of non-zero complex numbers for all $0\leq i\leq n$, $\imath\in\Sigma$ such that 
\begin{equation}
P^{(I)}(\Pi) \sim_{E(\Pi)} \prod\limits_{\imath\in\Sigma}P^{(I(\imath))}(\Pi,\imath)
\end{equation} for all $I=(I(\imath))_{\imath \in\Sigma}\in \{0,1,2,\cdots,n\}^{\Sigma}$.
Moreover, the relation is equivariant under the action of $\operatorname{Aut}(\C/F^{\mathrm{Gal}})$.

\end{thm}

\subsubsection{Shimura's conjecture}

The conjecture itself has its own interest. It reveals some inner relations among periods of different automorphic representations on different unitary groups in the same $L$-packet, which can be considered as a generalization of a conjecture of Shimura. \\

More precisely, let $E$ be a totally real field. Let $J_{E}$ be the set of real embeddings of $E$. 
Let $f$ be an arithmetic Hilbert cusp form inside a cuspidal automorphic representation $\pi$ of $\operatorname{GL}_{2}(\mathbb{A}_{E})$ with weights at least $2$ with the same parity at each archimedean place. We define the period $P(\pi)$ as the Petersson inner product of $f$. Moreover, if $D$ is a quaternion algebra and $\pi$ admits a Jacquet-Langlands transfer $\pi_{D}$ to $D$, we may define $P(\pi_{D})$ as the Petersson inner product of a non-zero algebraic form in $\pi_{D}$. Shimura conjectured that:

\begin{conj}(Shimura 1983)
For each $\sigma\in J_{E}$, there exists a non-zero complex number $P(\pi,\sigma)$, such that:
\begin{equation}\label{Shimura 1}
P(\pi)\sim \prod\limits_{\sigma\in J_{E}}P(\pi,\sigma)
\end{equation}
\begin{equation}\label{Shimura 2}
\text{ and }P(\pi_{D})\sim \prod\limits_{\sigma\in J_{E}, \text{ split for D}}P(\pi,\sigma)
\end{equation}

\end{conj}

This conjecture was proved under some local hypotheses by M. Harris in \cite{harrisunitary} and was improved by H. Yoshida (cf. \cite{yoshidashimuraconjecture}). The paper of M. Harris is very long and involves many techniques which seem extremely difficult to generalize. In this paper, we prove Conjecture \ref{conjmain} by a new and simpler method.\\

\subsubsection{The proof}

We now explain the main idea of our proof of Conjecture \ref{conjmain}. We may assume that $n\geq 2$. If $n=1$, the factorization follows directly from the factorization of CM periods (c.f. Proposition \ref{propCM}).\\

Let $d$ be the degree of $F^{+}$ over $\Q$. We observe that the left-hand side of \eqref{conjmainformula} involves $(n+1)^{d}$ periods and the right-hand side involves only $d(n+1)$ periods. The relation is only possible when there are many relations among the periods $P^{(I)}(\Pi)$ on the left-hand side. Instead of defining the local periods $P^{(i)}(\Pi,\imath)$ explicitly, we first reinterpret Conjecture $0.2$ as the following relations among the global periods $P^{(I)}(\Pi)$ (c.f. equations \eqref{relation1} and \eqref{factorization equation}):\\

 Let $I_{1},I_{2}\in \{0,1,2,\cdots,n\}^{\Sigma}$. We assume that for all $\imath\in\Sigma$, $I_{1}(\imath)\neq I_{2}(\imath)$. Let $\imath_{0}$ be any element in $\Sigma$. We define $I'_{1}, I'_{2}\in \{0,1,2,\cdots,n\}^{\Sigma}$ as follows: $I'_{1}=I_{1}$ and $I'_{2}=I_{2}$ at places different from $\imath_{0}$, and $I'_{1}(\imath_{0})=I_{2}(\imath_{0})$, $I'_{2}(\imath_{0})=I_{1}(\imath_{0})$. Then we have:
 \begin{equation}\label{introbi}
 P^{(I_{1})}(\Pi)P^{(I_{2})}(\Pi)\sim_{E(\Pi)}P^{(I'_{1})}(\Pi)P^{(I'_{2})}(\Pi).
 \end{equation}

The idea to prove these relations is to relate both sides to CM periods, Whittaker periods and critical values of certain $L$-functions. More precisely, we take $\chi_{1}$, $\chi_{2}$, Hecke characters of $F$ such that $P^{(I_{i})}(\Pi)$ can be related directly to the critical values of $L(s,\Pi\otimes \chi_{i})$ for each $i=1,2$ (c.f. \cite{harris97}, \cite{guerbperiods}, \cite{guerberofflin}, \cite{harrisunitaryshimura}). \\

We first prove when $I_{1}$ and $I_{2}$ has no compact signature, i.e., $I_{1}, I_{2}\in \{1,2,\cdots, n-1\}^{\Sigma}$ with $n\geq 4$. We call this case the \textbf{restricted case}. In this case, we can extend the isobaric sum $\chi_{1}\boxplus \chi_{2}$ to an Eisenstein representation $\tau$ of $\operatorname{GL}_{n-1}(\Acm)$ by adding suitable Hecke characters such that the highest weights associated to the pair $(\Pi,\tau)$ are balanced (c.f. equation \eqref{balanced}).\\

In the balanced case, the critical values of $L(s,\Pi\times \tau)$ can be realized as cup-products in the top degree of cohomology spaces, and we can hence express their critical values in terms of Whittaker periods $p(\Pi)$ and $p(\tau)$ (c.f. \cite{harrismotivic}, \cite{grobnerappendix}). As $\tau$ is the isobaric sum of Hecke characters, its Whittaker period can be calculated in terms of critical values of Hecke characters (c.f. \cite{grobnerlin}) and can hence be related to CM periods (c.f. \cite{harrisunitary}).\\
 
 On the other hand, $L(s,\Pi\times \tau)$ is also equal to the product of $L$-functions of $\Pi$ twisted by Hecke characters where $P^{(I_{1})}(\Pi)P^{(I_{2})}(\Pi)$ naturally appears. We now replace $(I_{1},I_{2})$ by $(I'_{1},I'_{2})$. More precisely, we choose $\chi_{1}'$, $\chi_{2}'$ be two Hecke characters of $F$ such that $\chi'_{1,\imath}=\chi_{1,\imath}$ and $\chi'_{2,\imath}=\chi_{2,\imath}$ for $\imath\neq \imath_{0}$, $\chi'_{1,\imath_{0}}=\chi_{2,\imath_{0}}$ and $\chi'_{2,\imath_{0}}=\chi_{1,\imath_{0}}$. We repeat the calculations with $\chi'_{1}$ and $\chi'_{2}$ while the other constructions remain the same. Comparing the two formulas
at the same critical point gives \eqref{introbi}.\\

In the general case, we assume $n$ is odd for simplicity. We consider the isobaric sum $\tau:=\Pi\boxplus \chi_{1}^{c}\boxplus \chi_{2}^{c}$, an automorphic representation of $\operatorname{GL}_{n+2}(\Acm)$, and take $\rho$ to be a cohomological conjugate self-dual cuspidal automorphic representation of $\operatorname{GL}_{n+3}(\Acm)$ such that the pair $(\rho,\tau)$ is balanced. Again we can relate special values of $L(s,\rho\times \tau)$ for critical $s$ in terms of Whittaker periods of $\rho$ and $\tau$, say $p(\rho)$ and $p(\tau)$. \\

The Whittaker period $p(\tau)$ can be related to $p(\Pi)$, $L(1,\Pi\otimes \chi_{1})$, $L(1,\Pi\otimes \chi_{2})$ and some CM periods. The product  $P^{(I_{1})}(\Pi)P^{(I_{2})}(\Pi)$  then appears.\\

On the other hand, $L(s,\rho\times \tau)=L(s,\rho\times \Pi)L(s,\rho\otimes \chi_{1}^{c})L(s,\rho\otimes \chi_{2}^{c})$. We can relate $L(s,\rho\otimes \chi_{1}^{c})L(s,\rho\otimes \chi_{2}^{c})$ to the product of two arithmetic periods $P^{(I(\rho,\chi_{1}^{c}))}(\rho)P^{(I(\rho,\chi_{2}^{c}))}(\rho)$ of $\rho$. \\

We then replace $(I_1,I_2)$ by $(I'_1,I'_2)$ by taking $\chi'_{1}$ and $\chi'_{2}$ as above, keeping the same
$\rho$ and the same critical point. The archimedean component of
$\tau$ is unchanged up to isomorphism, so comparing the two formulas
reduces \eqref{introbi} to the corresponding relation for $\rho$.
Since all the signatures occurring for $\rho$ take values in
$\{1,\ldots,n+2\}$, this relation follows from the restricted case.\\

We remark that the whole argument only works if the critical values involved are non-vanishing. We need some regularity conditions or some non-vanishing hypotheses to guarantee that.

\bigskip

\subsubsection{Structure of the paper}
\begin{itemize}
\item In section $1$, we introduce the basic notion and definitions.
\item In section $2$, we study the Galois twists of cohomological automorphic representations both on unitary groups and on $\operatorname{GL}_{n}$.
\item In section $3$, we introduce various automorphic periods including the $CM$ periods and the arithmetic automorphic periods.
\item In section $4$ we define the Betti-Whittaker periods and establish a relation between the Betti-Whittaker periods and the arithmetic automorphic periods. This is the key step in the proof of the restricted case.
\item In section $5$ we first reduce the main conjecture to the relations among global periods, and then give a very short and elegant proof in the restricted case. We then finish the proof in the complete case.
\item In section $6$ we give a motivic explanation of our main results, and introduce some applications of our main results; in particular, we introduce the two papers \cite{GHL25}, \cite{GHLR26} where we prove Deligne's conjecture for Rankin-Selberg $L$-functions over CM fields.\\
\end{itemize}

The idea of this paper was already contained in my thesis \cite{linthesis}, and an earlier version was written in the setting of unitary similitude groups \cite{linfactorisation}. For personal reasons, that version was never submitted. Later we decided to work directly with unitary groups in our joint work \cite{GHL25,GHLR26}. To make the constructions in this paper compatible with those in our joint work, I decided to rewrite the paper in the same setting and to include some more detailed constructions.\\

The results in the current paper are all equivariant under the action of $\operatorname{Aut}(\C/F^{\mathrm{Gal}})$. The author wishes to work out the full Galois equivariancy under $\operatorname{Aut}(\C)$ in a future collaboration with Shih-Yu Chen.\\

\textbf{Declaration of AI use.}
The author used ChatGPT-6.3 Astra solely for proofreading
and language editing. No AI tools were used to develop
the mathematical ideas or proofs.

\subsection*{Acknowledgements}

I would like to thank Michael Harris for introducing me to this question and for reading early drafts of this paper, even while on a flight. I am grateful to Henri Carayol and Kartik Prasanna for their careful reading of earlier versions and for their useful comments. I would also like to thank Shih-Yu Chen, H. Grobner and A. Raghuram for helpful discussions, and Chunhui Liu for reading through the introduction.\\

\section{Preliminaries}

\subsection{Number fields and associated characters} \label{sect:fields}

\text{}\\

We let $\Qbar$ be the algebraic closure of $\Q$ in $\C$. All number fields are considered as subfields of $\Qbar$.
For $\mathcal{F}$ a number field, we let $J_\mathcal{F}$ be its set of complex field-embeddings $\imath: \mathcal{F}\hra\C$. We will write $S_\infty(\mathcal{F})$ for its set of archimedean places, $\O_\mathcal{F}$ for its ring of integers, $\A_\mathcal{F}$ for its ring of adeles, and $\mathcal{F}^{Gal}$ for the Galois closure of $\mathcal{F}$ in $\overline\Q\subset\C$. \\

Throughout our paper, $\cm$ will be reserved in order to denote a CM-field of dimension $2d = \dim_\Q \cm$. The set of archimedean places of $F$ is abbreviated $S_\infty=S_\infty(\cm)$. We will choose a section $S_\infty \ra J_F$ and may hence identify a place $v\in S_\infty$ with an ordered pair of conjugate complex embeddings $(\imath_v,\bar\imath_v)$ of $\cm$, where we will drop the subscript ``$v$'' if it is clear from the context. This order in turn fixes a choice of a CM-type $\Sigma:=\{\imath_v : v\in S_\infty\}$. The maximal totally real subfield of $\cm$ is denoted $\tr$. Its set of archimedean places will be identified with $S_\infty$, and we let Gal$(\cm/\tr)=\{1,c\}$. \\

We extend the quadratic Hecke character $\varepsilon=\varepsilon_{\cm/\tr}: (\tr)^\times\backslash \A^\times_{\tr}\ra\C^\times$, associated to $\cm/\tr$ via class field theory, to a conjugate self-dual Hecke character $\eta: \cm^\times\backslash\A_{\cm}^\times\ra\C^\times$. At $\imath \in \Sigma$, we have $\eta_\imath (z)=z^{t_\imath} \bar z^{-t_\imath}$, where $t_\imath \in\tfrac12+\Z$. For the scope of this paper, we may assume without loss of generality that $t_\imath=\tfrac12$ for all $\imath\in \Sigma$, \cite[\S 6.9.2]{bel-chen}. We define $\psi:=\eta\|\cdot\|^{1/2}$, which is an algebraic Hecke character;  here $\|\cdot\|$ is the normalized absolute value. In particular, $\psi_{\imath}(z)=z$ for any $\imath\in \Sigma$.\\

If $\chi$ is a Hecke character of $\cm$, we denote by $\widecheck{\chi}$ its conjugate inverse $(\chi^{c})^{-1}$. \\

Throughout the text, let $S$ be a finite set of places of $F$ containing $S_{\infty}$ such that all the data are unramified outside $S$. We denote by $L^{S}(s,\cdot):=\prod_{v\notin S}L_v(s,\cdot)$ the partial $L$-function defined as the product of the local $L$-factors at finite places outside $S$. We assume that $S$ is stable under complex conjugation.\\

If $G$ is any reductive algebraic group over a number field $\mathcal{F}$, we write $Z_G/\mathcal{F}$ for its center, $G_\infty:=R_{\mathcal{F}/\Q}(G)(\R)$ for the real Lie group of $\R$-points of the Weil-restriction of scalars from $\mathcal{F}/\Q$ and denote by $K_{G,\infty}\subseteq G_\infty$ the product of $(Z_G)_\infty$ and a fixed choice of a maximal compact subgroup of $G_\infty$. 

Lower case gothic letters denote the Lie algebra of the corresponding real Lie group (e.g., $\g_{n,v}=Lie(\operatorname{GL}_{n}(\cm_v))$, $\K_{U,v}=Lie(K_{U,v})$, $\h_v=Lie(H(\tr(v)))$, etc. ...). \\

\subsection{Relations of rationality and Galois equivariance}

 \text{}\\

 \begin{defn}[i]\label{definition algebraic relation}
Let  $E,L\subset \C$ be subfields and let $x, y\in E\otimes_\Q\C$. We write 
$$x\sim_{E\otimes_{\Q} L} y,$$ if either $y=0$, or, if $y$ is invertible and there is an $\ell\in E\otimes_\Q L$ such that $x=\ell y$ (multiplication being in terms of $\Q$-algebras). If the field $L$ equals $\Q$, it will be omitted in notation. \\

(ii) Let $E,L\subset\C$ again be subfields. Let $\underline x=\{x(\sigma)\}_{\sigma\in {\rm Aut}(\C)}$ and $\underline y=\{y(\sigma)\}_{\sigma\in {\rm Aut}(\C)}$ be two families of complex numbers. We write
$$\underline x\sim_{E} \underline y$$ 
and say that this relation {\it is equivariant under} Aut$(\C/L)$, if either $y(\sigma)=0$ for all $\sigma\in {\rm Aut}(\C)$, or if $y(\sigma)$ is invertible for all $\sigma\in {\rm Aut}(\C)$ and the following two conditions are verified:
\begin{enumerate}
\item $\cfrac{x(\sigma)}{y(\sigma)}\in \sigma(E)$ for all $\sigma$.
\item $\varrho\left(\cfrac{x(\sigma)}{y(\sigma)}\right)=\cfrac{x(\varrho\sigma)}{y(\varrho\sigma)} $ for all $\varrho\in {\rm Aut}(\C/L)$ and all $\sigma\in {\rm Aut}(\C)$.
\end{enumerate}
\end{defn}
Obviously, one may replace the first condition by requiring it only for all $\sigma$ running through representatives of ${\rm Aut}(\C/L)\backslash {\rm Aut}(\C)$. In particular, if $L=\Q$, one only needs to verify it for the identity $id\in {\rm Aut}(\C)$.\\

\begin{rem}[Aut$(\C)$-families vs. $\C^{|J_{E}|}$-tuples]\label{rem:Ealg}
Let $\underline x=\{x(\sigma)\}_{\sigma\in {\rm Aut}(\C)}$ and $\underline y=\{y(\sigma)\}_{\sigma\in {\rm Aut}(\C)}$ be two ${\rm Aut}(\C)$-families and assume we are given two number fields $E,L\subset \C$. If the individual numbers $x(\sigma)$, $y(\sigma)$ only depend on the restriction of $\sigma$ to $E$, then we may identify $\underline x$ and $\underline y$ canonically with elements $x,y\in\C^{|J_{E}|}\cong E\otimes_\Q\C$. The assertion that $\underline x\sim_{E} \underline y$, equivariant under Aut$(\C/L)$ implies that $x\sim_{E\otimes_{\Q} L} y$. \\

Conversely, any element $x\in E\otimes_\Q\C \cong \C^{|J_{E}|}$ can be extended to a ${\rm Aut}(\C)$-family $\underline x=\{x(\sigma)\}_{\sigma\in {\rm Aut}(\C)}$, putting $x(\sigma):=x_{\sigma|_E}$. If we assume moreover that $E$ contains $L^{Gal}$, then for $x,y\in  E\otimes_\Q\C \cong \C^{|J_{E}|}$, the assertion $x\sim_{E\otimes_{\Q} L} y$ implies that $\underline x\sim_{E} \underline y$, equivariant under Aut$(\C/L)$.  \\

In this paper, we prove assertions of the second type here, which is generally a little bit stronger than the first one. But as we are always in the situation that $E$ contains $L^{Gal}$, the two assertions are equivalent, and we will jump between them without further mention.  \\

In general, if one is interested in automorphic $L$-functions and automorphic periods as in the current paper, it is more natural to first fix an embedding of $E$ in $\C$ and consider the action of $\operatorname{Aut}(\C)$. On the other hand, if one is interested in motivic periods and motivic $L$-functions, for example, as in section $3$ of \cite{GHL25}, it is then more natural to consider them as elements in $E\otimes_{\Q}\C$.\\

\end{rem}

\begin{rem}
We note that the relation above is in general neither symmetric nor transitive. However, it becomes an equivalence relation when restricted to invertible elements.
\end{rem}

In practice, we sometimes prove relations over a large number field $E$. The following lemma allows to reduce $E$ to smaller number fields easily. (cf. Lemma 1.34 of \cite{grobnerlin}. Note that the field $L$ here is denoted by $\F$, and the field $E$ here is denoted by $L$ in the \textit{loc. cit}).\\
\begin{lem}[Minimizing-Lemma]\label{minimize}
Let  $E,L\subset\C$ be subfields. Let $\underline x=\{x(\sigma)\}_{\sigma\in {\rm Aut}(\C)}$ and $\underline y=\{y(\sigma)\}_{\sigma\in {\rm Aut}(\C)}$ be two families of complex numbers.  We suppose that $y(\sigma)\neq 0$ for all $\sigma\in {\rm Aut}(\C)$. If $E$ contains $L^{Gal}$ and the complex numbers $x(\sigma)$ and $y(\sigma)$ depend only on the restriction of $\sigma$ to $E$, then the second condition of Def.\ \ref{definition algebraic relation} (ii) implies the first, namely, if $\varrho\left(\cfrac{x(\sigma)}{y(\sigma)}\right)=\cfrac{x(\varrho\sigma)}{y(\varrho\sigma)} $ for all $\varrho\in {\rm Aut}(\C/L)$ and all $\sigma\in {\rm Aut}(\C)$, then we have $\cfrac{x(\sigma)}{y(\sigma)}\in \sigma(E)$ for all $\sigma$.

\end{lem}

\medskip

\begin{cor}
We keep the notations and conditions in the previous lemma. Let $E'$ be any number field. If the family $\underline x\sim_{E'} \underline y$
and the relation is equivariant under Aut$(\C/L)$, then we have $\underline x\sim_{E} \underline y$
and the relation is equivariant under Aut$(\C/L)$.
\end{cor}

\subsection{Critical values of automorphic $L$-functions}
Deligne has defined the notion of {\it critical values} for the $L$-function $L^{S}(s,\mathbb{M})$ of a motive $\mathbb{M}$ in terms of Hodge types, cf.\ \cite{deligne79}. More precisely, for a pure motive $\mathbb M$ over $\Q$, its $l$-adic realization forms a compatible system of $Gal(\overline{\Q}/\Q)$-representations. In particular, we can define its Hasse--Weil $L$-function on some right half-plane, denoted by $L^{S}(s,\mathbb M)$. It is conjectured that this $L$-function has meromorphic continuation to the whole complex plane and satisfies a functional equation of the form
\begin{equation}
L_{f}(s,\mathbb{M})L_{\infty}(s,\mathbb{M})=\epsilon(s,\mathbb{M})L_{f}(1-s,\mathbb{M}^{\vee})L_{\infty}(1-s,\mathbb{M}^{\vee})
\end{equation}
where $\mathbb{M}^{\vee}$ is the dual motive of $\mathbb{M}$, $L_{\infty}(s,\mathbb{M})$ is an explicit product of Gamma factors determined by the Hodge types of $\mathbb{M}$, and $\epsilon(s,\mathbb{M})$ is the corresponding epsilon factor. (cf. equation $(1.2.3)$ of \cite{deligne79}).\\

Assuming that $\mathbb{M}$ corresponds to an automorphic representation $\pi$, such that $L^{S}(s,\mathbb{M})=L^{S}(s-\alpha,\pi_f)$ for some unique shift of the argument $\alpha=\alpha(\pi)\in\R$ due to different normalizations, we may translate Deligne's original definition to automorphic $L$-functions.\\

More precisely, assume an automorphic $L$-function has meromorphic continuation and a functional equation. A critical point for an automorphic $L$-function is an integer or a half-integer, depending on the normalization, such that the archimedean parts on both sides of the functional equation are holomorphic.\\

For example, let $\Pi$ be a cuspidal automorphic representation of $\operatorname{GL}_{n}(\Acm)$ and $\Pi'$ be a cuspidal automorphic representation of $\operatorname{GL}_{n'}(\Acm)$. We may define the complete Rankin-Selberg $L$-function $\Lambda(s,\Pi\times \Pi')=L_{f}(s,\Pi\times \Pi')L_{\infty}(s,\Pi\times \Pi')$ where $L_{f}(s,\Pi\times \Pi')$ is a product of finite local $L$-factors depending on the Hecke data, and $L_{\infty}(s,\Pi\times \Pi')$ is a product of $\Gamma$-factors depending on the infinity types. The completed $L$-function satisfies a precise functional equation (cf.\ \cite[Theorem~4.1(3)]{Cogdell}).\\

\begin{defn}
A complex number $s_0\in \cfrac{n+n'-2}{2}+\Z$ is called {\it critical} for $L^{S}(s,\Pi\times \Pi')$ if both $L_{\infty}(s,\Pi\times \Pi')$ and $L_{\infty}(1-s,\Pi^{\vee}\times \Pi'^{\vee})$ are holomorphic at $s=s_0$.
\end{defn}

We shall calculate the critical points in terms of infinity type explicitly in section \ref{criticalexplicit}.

\section{Galois twists of cohomological automorphic representations}

\subsection{Cohomological representations for $\operatorname{GL}_{n}$} \label{sect:coh}
\text{}\\

Let $G=\operatorname{GL}_{n}/\cm$. We let $\EE_\mu$ be an irreducible finite-dimensional representation of the real Lie group $G_{\infty}=Res_{\cm/\Q} \operatorname{GL}_{n,\infty} $ on a complex vector-space, given by its highest weight $\mu=(\mu_v)_{v\in S_\infty}$.\\
 
Throughout this paper, such a representation will be assumed to be algebraic: In terms of the standard choice of a maximal torus and a basis of its complexified Lie algebra, consisting of the functionals which extract the diagonal entries, this means that the highest weight of $\EE_\mu$ has integer coordinates, 
$$\mu(v)=(\mu(\imath_v),\mu(\bar\imath_v))=(\mu_{1}(\imath_v)\geq \mu_{2}(\imath_v)\geq \cdots \geq \mu_{n}(\imath_v),\mu_{1}(\bar\imath_v)\geq \mu_{2}(\bar\imath_v)\geq \cdots \geq \mu_{n}(\bar\imath_v))\in\Z^n\times \Z^n$$ for all $v\in S_\infty$. \\

We assume that $\mu$ is pure, i.e., $\mu_{i}(\imath_v)+\mu_{n+1-i}(\bar\imath_v)$ is a constant independent of $v$ and $\imath$.\\

Let $t$ be a positive integer. We say that a pure weight $\mu$ is {\bf t-regular}, if $\mu_{i}(\imath_v)-\mu_{i+1}(\imath_v)\geq t$ for all $v\in S_{\infty}$ and $1\leq i\leq n-1$. 
Hence, $\mu$ is regular in the usual sense (i.e., inside the open positive Weyl chamber) if and only if it is $1$-regular.\\

A representation $\Pi_\infty$ of $G_{n,\infty}$ is said to be {\bf cohomological} if there is a highest weight module $\EE_\mu$ as above such that $H^*(\g_{n,\infty},K_{\operatorname{GL}_{n},\infty},\Pi_\infty\otimes \EE^{\sf v}_\mu)\neq 0$. Here $\EE^{\sf v}_{\mu}$ is the dual of $\EE_{\mu}$. In this case, $\EE_\mu$ is uniquely determined by this property, and we say $\Pi_{\infty}$ is $t$-regular if $\EE_\mu$ is. \\

It can be shown that an irreducible generic representation $\Pi_\infty$ of $G_{n,\infty}$ is cohomological with respect to $\EE_\mu$ if and only if at each $v \in S_{\infty}$ it is of the form
\begin{equation}\label{eq:ind}
\Pi_{v} \cong {\rm Ind}_{B(\C)}^{G(\C)}[z_1^{\alpha_{1}(\imath_v)}\bar z^{\beta_{1}(\imath_v)}_1\otimes ...\otimes z_n^{\alpha_{n}(\imath_v)}\bar z^{\beta_{n}(\imath_v)}_n],
\end{equation}
where
\begin{equation}\label{hw and it}
\alpha_{i}(\imath_v)=\mu_{i}(\imath_v)+\tfrac{n+1}{2}-i; \beta_{i}(\imath_v)=\mu_{n+1-i}(\bar{\imath}_v)-\tfrac{n+1}{2}+i
\end{equation}

and induction from the standard Borel subgroup $B=TN$ is unitary, cf.\ \cite[Theorem 6.1]{enright} (See also \cite[\S 5.5]{grob-ragh} for a detailed exposition). The set $\{z^{\alpha_{i}(\imath_v)} \bar{z}^{\beta_{i}(\imath_v)}\}_{1\leq i\leq n}$ is called the {\bf infinity type} of $\Pi_v$. In particular, for each $v$, we have $\alpha_{1}(\imath_v)>\alpha_{2}(\imath_v)>\cdots>\alpha_{n}(\imath_v)$, $\beta_{1}(\imath_v)<\beta_{2}(\imath_v)<\cdots<\beta_{n}(\imath_v)$.\\

We remark that our equation (\ref{hw and it}) is different from some in the literature, as we have considered the dual of $\EE_\mu$ in the definition of cohomological representation.\\

For an automorphic representation $\Pi$ of $\operatorname{GL}_{n}(\Acm)$, we say $\Pi$ is {\bf cohomological} if $\Pi_{\infty}$ is.\\

Let $\Pi$ be a cohomological cuspidal automorphic representation of $\operatorname{GL}_{n}(\A_F)$. For any $\sigma\in{\rm Aut}(\C)$, we define the \textbf{rationality field} of $\Pi_{f}$, denoted by $\Q(\Pi_{f})$, to be the subfield of $\C$ fixed by $\{\sigma\in{\rm Aut}(\C)\mid \Pi_{f}^{\sigma}\cong \Pi_{f}\}$. Then it is well-known that $\Q(\Pi_{f})$ is a number field and $\Pi_{f}$ is defined over $\Q(\Pi_{f})$. (cf. \cite{clozel}). It is proved in Theorem 3.13 of the \textit{loc.cit} that there exists a unique cohomological cuspidal automorphic representation ${}^\sigma\Pi$ of $\operatorname{GL}_{n}(\A_F)$, with the property that $({}^\sigma\Pi)_f\cong {}^\sigma(\Pi_f):=\Pi_f\otimes_{\sigma^{-1}}\C$.

\subsection{Critical points for Rankin-Selberg $L$-function}\label{criticalexplicit}

Let now $\Pi$ (resp. $\Pi'$) be a cuspidal cohomological automorphic representation of $G_{n}(\Acm)$ (resp.\ $G_{n'}(\Acm)$) with infinity type $\{z^{\alpha_{i}(\imath_v)} \bar{z}^{\beta_{i}(\imath_{v})}\}_{1\leq i\leq n}$ (resp.\ $\{z^{\alpha'_{j}(\imath_{v})} \bar{z}^{\beta'_{j}(\imath_{v})}\}_{1\leq j\leq n'}$) at $v\in S_\infty$. By Lemma de pur\'{e}t\'{e} 4.9 of \cite{clozel}), there exists $w$ and $w'\in \Z$ such that $\alpha_{i}(\imath_v)+\beta_{i}(\imath_v)=-w$ for all $v$ and $i$, and $\alpha'_{j}(\imath_v)+\beta'_{j}(\imath_v)=-w'$ for all $v$ and $j$. We may assume that $\alpha_{1}(\imath_v)>\alpha_{2}(\imath_v)>\cdots >\alpha_{n}(\imath_v)$, $\beta_{1}(\imath_{v})<\beta_{2}(\imath_{v})<\cdots <\beta_{n}(\imath_{v})$ for all $i$ and $v$; and $\alpha'_{1}(\imath_v)>\alpha'_{2}(\imath_v)>\cdots >\alpha'_{n'}(\imath_v)$, $\beta'_{1}(\imath_{v})<\beta'_{2}(\imath_{v})<\cdots <\beta'_{n'}(\imath_{v})$ for all $j$ and $v$.\\

Recall that for $A\in \Z+\frac{n+n'-2}{2}$ and $B\in \Z+\frac{n+n'-2}{2}$, Tate's local $L$-factor of 
the character $z \mapsto z^{A} \bar{z}^{B}$ of $\C^*$ is 
$$L_{\infty}(s, z^{A} \bar{z}^{B}) := \ 2\, (2\pi)^{-(s+\frac{A+B}{2}+ \frac{|A-B|}{2})} \, \Gamma\left(s + \frac{A+B}{2} + \frac{|A-B|}{2}\right).$$

Note that $L_{\infty}(1-s,z^{-A} \bar{z}^{-B})= \ 2\, (2\pi)^{-(1-s - \frac{A+B}{2} + \frac{|A-B|}{2})} \, \Gamma\left(1-s - \frac{A+B}{2} + \frac{|A-B|}{2}\right).$

It is easy to see that for $s\in\Z+\frac{n+n'-2}{2}$, both $L_{\infty}(s, z^{A} \bar{z}^{B})$ and $L_{\infty}(1-s, z^{-A} \bar{z}^{-B})$ is holomorphic if and only if
\begin{equation}
-\frac{|A-B|}{2}<s+  \frac{A+B}{2} \leq \frac{|A-B|}{2}
\end{equation}

If $A+B=-w$, we can rewrite the above equation as
\begin{equation}
- |A+\frac{w}{2}|<s-  \frac{w}{2} \leq |A+\frac{w}{2}|.
\end{equation}

\bigskip

Consequently, we have
\begin{eqnarray}
 L_{\infty}(s,\Pi\times \Pi')&=&\prod\limits_{v\in S_{\infty}}\prod\limits_{1\leq i\leq n, 1\leq j\leq n'}L_{\infty}(s,z^{\alpha_{i}(\imath_{v})+\alpha'_{j}(\imath_{v})}\bar{z}^{\beta_{i}(\imath_{v})+\beta'_{j}(\imath_{v})})\nonumber
 \\ L_{\infty}(1-s,\Pi^{\vee}\times \Pi'^{\vee})&=&\prod\limits_{v\in S_{\infty}}\prod\limits_{1\leq i\leq n, 1\leq j\leq n'}L_{\infty}(1-s,z^{-\alpha_{i}(\imath_{v})-\alpha'_{j}(\imath_{v})}\bar{z}^{-\beta_{i}(\imath_{v})-\beta'_{j}(\imath_{v})})\nonumber
\end{eqnarray}

It follows then:
\begin{lem}\label{criticalcondition}
A number $s\in\Z+\frac{n+n'-2}{2}$ is critical for the Rankin-Selberg $L$-function $L^{S}(s,\Pi\times \Pi')$ if and only if
\begin{equation}
-\min\limits_{i,j,v}{\mid \alpha_{i}(\imath_{v})+\alpha'_{j}(\imath_{v})+\frac{w+w'}{2}\mid}   <s-\frac{w+w'}{2}\leq \min\limits_{i,j,v}{\mid \alpha_{i}(\imath_{v})+\alpha'_{j}(\imath_{v})+\frac{w+w'}{2}\mid}\end{equation}
\end{lem}

\bigskip

\subsection{Unitary groups and representations}\label{unitary}

Let $(V,\<\cdot,\cdot\>)$ be a $n$-dimensional non-degenerate $c$-hermitian space over $\cm$, we denote the corresponding unitary group over $F^+$ by $U(V)$. For each $\imath\in \Sigma$ we let $(r(\imath),s(\imath))$ denote the signature of the hermitian form on the complex vector space $V_{\imath} := V\otimes_{F,\imath} \C.$ For $v\in S_{\infty}$, we define $r(v):=r(\imath_v)$ and $s(v):=s(\imath_v).$ \\

Similarly, for a unitary group $U=U(V)$, an irreducible finite-dimensional representation of the real Lie group $U_\infty$ on a complex vector-space, given by its highest weight $\lambda=(\lambda(v))_{v\in S_{\infty}}$, $\lambda(v)\in\Z^n$, where $\lambda(v)=(\lambda_{1}(v)\geq \lambda_{2}(v)\geq \cdots \geq \lambda_{n}(v))$.\\

A representation $\pi_\infty$ of $U_\infty$ is said to be {\bf cohomological} if there is a finite dimensional-representation $\cF_\lambda$ of $U_{\infty}$ with highest weight $\lambda$ as above such that $H^*(\h_\infty,K_{U,\infty},\pi_\infty\otimes \cF^{\sf v}_\lambda)$ is non-zero. See \cite{bowa},\S I, for details. We say $\pi_\infty$ is cohomological with respect to the highest weight $\lambda$.\\

For an automorphic representation $\pi$ of $U(\Atr)$, we say $\pi$ is {\bf cohomological} if $\pi_{\infty}$ is.\\

We want to describe the Galois twist of representations of unitary groups. For that, we need to first describe the Galois twist of unitary groups.\\

More precisely, let $\sigma\in{\rm Aut}(\C)$ and let $V$ be as in section \ref{unitary}. Then there is a unique $c$-Hermitian space $^\sigma V$ over $F$, whose local invariants at the non-archimedean places of $F^+$ are the same as those of $V$ and whose signatures, indexed by the CM type
$\sigma\Sigma=\{\sigma\circ\imath:\imath\in\Sigma\}$, satisfy
\[
  ({}^\sigma r(\sigma\circ\imath),{}^\sigma s(\sigma\circ\imath))
  =(r(\imath),s(\imath))
  \qquad (\imath\in\Sigma),
\]
cf.\ \cite{Lan}. We let ${}^\sigma U:= U({}^\sigma V)$ be the attached unitary group over $F^+$. By definition, ${}^\sigma U(\A_{f})\cong U(\A_{f})$ and ${}^\sigma U_v\cong  U(F^+_{\sigma^{-1}\circ v})$ for any $v\in S_\infty$.\\

\subsection{Cute cohomology and Galois twist of representations of unitary groups}\label{cute}

Let $V$, $U$, $\{(r_{v},s_{v})\}_{v\in S_{\infty}}$ be as in the previous section. Let $\Ss = R_{\C/\R} \mathbb{G}_{m,\C}$, so that $\Ss(\R) = \C^\times$, canonically.  We may define a Shimura datum $(U,Y_V)$, as in \cite[\S 2.2]{harrisunitary}. Explicitly, the base point $y_V  \in Y_V$ at $v\in S_\infty$ is given by 

\begin{equation}\label{yV} y_{V,v}(z) = \begin{pmatrix}  (z/\bar{z})I_{r(v)} & 0 \\ 0 & I_{s(v)} \end{pmatrix}. \end{equation}

 Its stabilizer $U_y=:K_{U,\infty}$ in $U_\infty$ is isomorphic to $\prod_{v \in S_\infty} U(r(v))\times U(s(v))$.

The reflex field $E(U,Y_V)$ is the fixed field in $F^{\mathrm{Gal}}$ of the subgroup of $\mathrm{Gal}(F^{\mathrm{Gal}}/\Q)$ stabilizing the conjugacy class of the cocharacter $\kappa_V$ with $v$-component  $\kappa_{V,v}(z) = \begin{pmatrix}  zI_{r(v)} & 0 \\ 0 & I_{s(v)} \end{pmatrix}$. \\\\

To define a proper Galois twist of an automorphic representation of the unitary group, we need to have a rational structure on the representation. For that, we are interested in representations that contribute to the coherent cohomology of the Shimura variety with coefficients in an automorphic vector bundle. 

More precisely, at each $v\in S_\infty$, we write as usual $\h_{v,\C}= \k_{U,v,\C} \oplus \p^-_v \oplus \p^+_v$ for the Harish-Chandra decomposition of the complex reductive Lie algebra $\h_{v,\C}$, and let
$$\p^+:= \bigoplus_v \p^+_v, \quad\quad\p^- := \bigoplus_v \p^-_v  \quad\quad{\rm and}\quad\quad \q:=\k_{U,\infty,\C}\oplus \p^-$$
so that
$$\h_{\infty,\C} = \k_{U,\infty,\C} \oplus \p^-  \oplus \p^+=\q\oplus \p^+.$$

Here $\p^+$ and $\p^-$ identify naturally with the holomorphic and anti-holomorphic tangent spaces to $Y_V$ at the point $y$, chosen to fix our choice of $K_y=K_{U,\infty}$. The Lie algebra $\q=\q_y$ is a complex parabolic subalgebra of $\h_{\infty,\C}$ with Levi subalgebra $\k_{U,\infty,\C}$. \\\\

Let $\W_\Lambda$ be an algebraic irreducible finite-dimensional representation of $K_{U,\infty}$ with highest weight $\Lambda\in\prod_{v\in S_\infty}\Z^n$. Write $\W^{\sf v}_{\Lambda}$ for its contragredient. By \cite{H90}, \S 2.1, the representation $\W^{\sf v}_{\Lambda}$ defines an automorphic vector bundle $[\W^{\sf v}_{\Lambda}]$ on the Shimura variety $Sh(U,Y_V)$. Algebraicity of $\W_\Lambda$ implies that the canonical and sub-canonical extensions of the $U(\A_{F^+,f})$-homogeneous vector bundle $[\W^{\sf v}_{\Lambda}]$ give rise to coherent cohomology theories which are both defined over a finite extension of the reflex field, cf.\ \cite{H90}, Proposition 2.8. We let $E(\Lambda)$ denote a number field over which there is such a rational structure.  \\\\

We denote by $H_!^*([\W^{\sf v}_{\Lambda}]):=H_!^*(Sh(U,Y_V),  [\W^{\sf v}_{\Lambda}] )$ the interior cohomology of $[\W^{\sf v}_{\Lambda}]$, cf.\ \cite{H90} \S (3.5.6). This is in contrast to \cite{H14,H90}, where the notation $\bar{H}$ was used.  Interior cohomology, being the image of a rational map, has a natural rational structure over  $E(\Lambda)$. It is well-known that every class in $H_!^*([\W^{\sf v}_{\Lambda}])$ is representable by square-integrable automorphic forms (\cite{H90}, Theorem 5.3) and that the $(\q, K_{U,\infty})$-cohomology of the space of cuspidal automorphic forms injects into $H_!^*([\W^{\sf v}_{\Lambda}])$ (\cite{H90}, Proposition 3.6). \\\\

Let $H^*_{cute}([\W^{\sf v}_{\Lambda}]) \subseteq H_!^*([\W^{\sf v}_{\Lambda}])$ denote the subspace of classes, represented by cuspidal automorphic forms, contained in {\bf cu}spidal representations that are {\bf te}mpered at all places of $F^+$, where $U$ is unramified. Similarly, let $\A_{cute}(U)$ be the corresponding space of cuspidal automorphic forms on $U(\A_{F^+})$, which give rise to representations which are tempered at all places of $F^+$, where $U$ is unramified. So we have, 
\begin{equation}H^*(\q,K_{ U,\infty},\A_{cute}(U)\otimes \W^{\sf v}_\Lambda)\cong H^*_{cute}([\W_{\Lambda}^{\sf v}]).
\end{equation}

We know that a cuspidal automorphic representation $\pi\in \A_{cute}(U)$ of $U(\A_{F^+})$ contributes non-trivially to the cute cohomology if and only if $\pi$ is cohomological and tempered (cf. Proposition 3.4 of \cite{GHL25}). Moreover, for such $\pi$ we have $\pi_\infty$ is in the discrete series and $\pi$ occurs with multiplicity one in $L^2(U(F^+)\backslash U(\A_{F^+}))$. Consequently,  the subspace $H^*_{cute}([\W^{\sf v}_{\Lambda}])$ of $H_!^*([\W^{\sf v}_{\Lambda}])$  is rational over $E(\Lambda)$ (cf. Proposition 3.5 of the \textit{loc.cit}).\\

Suppose that, for each $v\in S_\infty$, the sum of the highest weight
of $\W_{\Lambda_v}^{\sf v}$ and $\rho_n$ is regular, where $\rho_n$
is the half-sum of the positive absolute roots at $v$.
Then there is a unique discrete series representation $\pi_{\Lambda_v}$
of $U(F_v^+)$ and a unique degree $q(\Lambda_v)$ at each $v$ such that
\[
   H^{q(\Lambda_v)}(\q_v,K_{U,v},
   \pi_{\Lambda_v}\otimes\W_{\Lambda_v}^{\sf v})\neq 0.
\]
Moreover, this cohomology space is one-dimensional
(cf.\ \cite[Theorem~2.10]{harrisimrn}).\\

Consequently, let $\pi \subset \A_{cute}(U)$ be an irreducible representation, then $\pi$ contributes non-trivially to $H^{*}_{cute}([\W^{\sf v}_{\Lambda}])$ if and only if $\pi_{v}\cong \pi_{\Lambda_v}$ for every $v\in S_\infty$. In this case, the number $q(\Lambda):=\sum_{v\in S_{\infty}}q(\Lambda_v)$ is the only index such that $H^{*}(\q,K_{U,\infty},\pi_\infty\otimes \W^{\sf v}_\Lambda)\neq 0$. We call $q:=q(\Lambda)$ the \textbf{cohomological degree} of $\pi$.

\begin{rem}(\textbf{cohomological degree})\label{cohomological degree}

Write $W$ for the Weyl group $W(\lieG_{\C},\lieT_{\C})$ and $W_{c}$ for the Weyl group $W(\lieK_{\C},\lieT_{\C})$ where $\lieT$ is the Lie-algebra of the Levi subgroup of diagonal matrices. We can identify $W$ with $\prod\limits_{v\in S_{\infty}}\mathfrak{S}_{n}$ and $W_{c}$ with $\prod\limits_{v\in S_{\infty}}\mathfrak{S}_{r(v)}\times \mathfrak{S}_{s(v)}$ where $\mathfrak{S}$ refers to the standard permutation group. For $w\in W$, we write the length of $w$ by $l(w)$.\\

We let $W^\q$ be the set of attached Kostant representatives of $W_{c}\backslash W$, i.e., a set of representatives with minimal length. We may identify $W^\q$ with 

$$
\left(
w_{1}(v)<w_{2}(v)<\cdots<w_{r(v)}(v),
\quad
w_{r(v)+1}(v)<w_{r(v)+2}(v)<\cdots<w_{n}(v)
\right)_{v\in S_{\infty}}.
$$\\

Let $\pi$ be as in Lemma \ref{cuterep}, cohomological with respect to the highest weight $\lambda$.
Suppose that $\pi$ contributes to the cute cohomology with coefficients in $\W_\Lambda^{\sf v}$.
At each $v$, write $r=r(v)$ and $s=s(v)$ and suppress $v$ on the entries of the weights.
The highest weight of $\cF_\lambda^{\sf v}$ is $(-\lambda_n,\ldots,-\lambda_1)$.
Taking the dual of $\W_\Lambda$ reverses the order within each of the two blocks and changes the signs.
Thus there exists $w\in W^\q$ such that at each $v$
\[
  \begin{aligned}
    &(-\Lambda_r,\ldots,-\Lambda_1\,;\,-\Lambda_n,\ldots,-\Lambda_{r+1})\\
    &\hspace{2em}=w_v\bigl((-\lambda_n,\ldots,-\lambda_1)+\rho_n\bigr)-\rho_n,
  \end{aligned}
\]
where $\rho_n$ is the half-sum of the positive absolute roots at $v$.
The cohomological degree is $q(\Lambda)=\sum_{v\in S_\infty}r(v)s(v)-l(w)$
(cf.\ \cite[\S3.5, (3.5.1)]{guerbperiods}).

\end{rem}

\begin{df}

We call $\pi$ \textbf{holomorphic} if its cohomological degree is $0$.
In this case $w$ is the longest element in $W^\q$. At each $v$, put $r=r(v)$ and $s=s(v)$.
In the preceding formula $w$ moves the last $r$ entries to the first block.
The difference $w(\rho_n)-\rho_n$ is $-s$ on the first block and $r$ on the second.
Taking the dual within each block gives
\begin{equation}\label{holomorphicweight}
   \Lambda_v=(\lambda_1(v)+s,\ldots,\lambda_r(v)+s\,;\,
                \lambda_{r+1}(v)-r,\ldots,\lambda_n(v)-r).
\end{equation}

We call $\pi$ \textbf{antiholomorphic} if its cohomological degree is
$\dim Y_V=\sum_{v\in S_\infty}r(v)s(v)$. In this case $w$ is the identity element, and
\begin{equation}\label{antiholomorphicweight}
   \Lambda_v=(\lambda_{s+1}(v),\ldots,\lambda_n(v)\,;\,
                \lambda_1(v),\ldots,\lambda_s(v)).
\end{equation}

We refer to Proposition 2.2.7 of \cite{harris97} for more details.\\
\end{df}

 \bigskip

We now define the Galois twist of $\pi \subset \A_{cute}(U)$ which contributes non-trivially in the cute cohomology.\\

Let $\sigma\in Aut(\C)$. Recall ${}^\sigma U(\A_{f})\cong U(\A_{f})$ and ${}^\sigma U_v\cong U(F^{+}_{\sigma^{-1}\circ v})$ for any $v\in S_\infty$. We may define ${}^\sigma \p^+$, ${}^\sigma \p^-$ and ${}^\sigma \q$ similarly.

For each $v\in S_\infty$, we use
$\sigma\circ\imath_{\sigma^{-1}\circ v}\in\sigma\Sigma$
as the distinguished embedding above $v$ for the twisted datum.
The formulas for $y_{{}^\sigma V}$, ${}^\sigma\Lambda$ and
${}^\sigma\!\pi$ below are written with this convention.

We define the twisted Shimura datum $({}^\sigma U, Y_{{}^\sigma V})$ by letting the base point $y_{{}^\sigma V}\in Y_{{}^\sigma V}$ be

\begin{equation} y_{{{}^\sigma V}, v}(z) = \begin{pmatrix}  (z/\bar{z})I_{r_{\sigma^{-1}\circ v}} & 0 \\ 0 & I_{s_{\sigma^{-1}\circ v}} \end{pmatrix} \end{equation}

Let $\Lambda$ be as before. We define ${}^\sigma \Lambda$ an irreducible, finite-dimensional representation of $K_{{}^\sigma U,\infty}$ by $({}^\sigma \Lambda)_{v}= \Lambda_{\sigma^{-1}\circ v}$. Then ${}^\sigma \Lambda$ defines an automorphic vector bundle $[\W^{\sf v}_{{}^\sigma \Lambda}]$ on $Sh({}^\sigma U, Y_{{}^\sigma V})$.

We abridge $H^{*}_{cute}(Sh({}^\sigma U, Y_{{}^\sigma V}), [\W^{\sf v}_{{}^\sigma \Lambda}])$ simply by $H^{*}_{cute}([\W^{\sf v}_{{}^\sigma \Lambda}])$.

\begin{lem}(Lemma 3.11 of \cite{GHL25})\label{cuterep}
Let $\pi \subset \A_{cute}(U)$ be an irreducible representation, which contributes non-trivially to $H^{*}_{cute}([\W^{\sf v}_{\Lambda}])$. Then, for each $\sigma\in {\rm Aut}(\C)$, there is a unique cohomological tempered cuspidal automorphic representation ${}^\sigma\!\pi$ of ${}^\sigma U(\A_{F^+})$, such that $({}^\sigma\!\pi)_f\cong {}^\sigma\!(\pi_f)$ and which contributes non-trivially to $H^{*}_{cute}([\W^{\sf v}_{{}^\sigma \Lambda}])$. More precisely, for any $v\in S_\infty$, $({}^\sigma\!\pi)_v\cong \pi_{\sigma^{-1}\circ v}$.
In particular, $\pi$ and ${}^\sigma\!\pi$ have the same cohomological degree.
\end{lem}

\begin{df}(The coefficient field)

Recall that for $\pi$ as in the above lemma, the $(\h_\infty, K_{U,\infty},U(\A_{F^+,f}))$-module of smooth and $K_{U,\infty}$-finite vectors in $\pi$ may be defined over a number field $E(\pi)\supseteq\Q(\pi_f)$, cf.\ \cite{harrisimrn} Corollary 2.13 \& Proposition 3.17. We may assume that $E(\pi)$ contains $E(\Lambda)F^{\mathrm{Gal}}$.
\end{df}

\subsection{Automorphic periods on unitary Shimura varieties}

\begin{df}
Let $\pi$ be as in Lemma~\ref{cuterep}. By multiplicity one and the rationality of cute cohomology
(\cite[Propositions~3.4 and~3.5]{GHL25}), the $\pi_f$-isotypic component
$H^{*}_{cute}([\W^{\sf v}_{\Lambda}])[\pi]$ determines an $E(\pi)$-rational structure on $\pi_f$,
called the \textbf{de Rham rational structure}
(cf.\ \cite[Definition~2.21]{harrisimrn} and, when $BC(\pi)$ is cuspidal,
\cite[Theorem~3.4]{harrisunitaryshimura}).\\

Let $f$ be a non-zero automorphic form corresponding to a de Rham
rational class under the trivialization of \cite[\S3.4]{harrisimrn}.
The \textbf{arithmetic automorphic period} $Q(\pi)$ is represented
by the Petersson inner product $\langle f,f\rangle$. It is
well-defined up to multiplication by an element of $E(\pi)^\times$
and is characterized by \cite[Proposition~3.19]{harrisimrn}.

Taking the Galois conjugates of the rational class and of the Shimura
variety gives the family
\[
   \bigl(Q({}^{\sigma}\pi)\bigr)_{\sigma\in{\rm Aut}(\C)}
\]
of \cite[Lemma~3.20]{harrisimrn}. With compatible choices of
representatives, the $\sigma$-component depends only on
$\sigma|_{E(\pi)}$. Thus the family defines a class in
\[
   (E(\pi)\otimes_{\Q}\C)^\times/E(\pi)^\times
\]
in the sense of Definition~\ref{definition algebraic relation}.
\end{df}

\bigskip

We now define the period $B(\pi)$ which occurs in the doubling formula
of \cite[Theorem~7.1]{harrisunitaryshimura}. Let $\pi$ be as in
Lemma~\ref{cuterep} and suppose that $\pi_\infty$ is antiholomorphic.
Thus $\pi$ contributes to
\[
   H_{cute}^{\dim Y_V}
   (Sh(U,Y_V),[\W_\Lambda^{\sf v}]).
\]
We write $[\W_{\Lambda^D}^{\sf v}]$ for the Serre dual of
$[\W_\Lambda^{\sf v}]$, so that
\[
   [\W_{\Lambda^D}^{\sf v}]
   \cong [\W_\Lambda]\otimes\Omega_{Sh(U,Y_V)}^{\dim Y_V}.
\]
Complex conjugation of automorphic forms gives an antilinear
isomorphism
\[
   c_B\colon
   H_{cute}^{0}
   (Sh(U,Y_V),[\W_{\Lambda^D}^{\sf v}])[\pi^\vee]
   \xrightarrow{\sim}
   H_{cute}^{\dim Y_V}
   (Sh(U,Y_V),[\W_\Lambda^{\sf v}])[\pi].
\]
On these cuspidal summands, cup product followed by the trace gives
the Serre pairing
\[
\begin{aligned}
   H_{cute}^{\dim Y_V}
   (Sh(U,Y_V),[\W_\Lambda^{\sf v}])[\pi]
   &\otimes
   H_{cute}^{0}
   (Sh(U,Y_V),[\W_{\Lambda^D}^{\sf v}])[\pi^\vee]
   \longrightarrow \C,\\
   f\otimes h
   &\longmapsto [f,h]_{\rm Ser}
   =\operatorname{Tr}(f\cup h).
\end{aligned}
\]
We refer to \cite[(3.7)]{harrisunitaryshimura} for the compatibility
of $c_B$ with this pairing.

Under the identification $U(-V)=U(V)$, the representation
$\pi_\infty^\vee$ is holomorphic for $Y_V$ and antiholomorphic
for $Y_{-V}$. We denote its coefficient bundle in degree $\dim Y_V$
on $Sh(U,Y_{-V})$ by $[\W_{\Lambda^\flat}^{\sf v}]$.
The change of polarization gives a $\C$-linear,
$U(\Atrf)$-equivariant isomorphism
\[
   F_\infty\colon
   H_{cute}^{\dim Y_V}
   (Sh(U,Y_{-V}),[\W_{\Lambda^\flat}^{\sf v}])[\pi^\vee]
   \xrightarrow{\sim}
   H_{cute}^{0}
   (Sh(U,Y_V),[\W_{\Lambda^D}^{\sf v}])[\pi^\vee]
\]
(cf.\ \cite[(3.9)]{harrisunitaryshimura}).

Taking $E(\pi)$ large enough to define both rational structures,
choose $E(\pi)$-rational classes
\[
\begin{aligned}
   f  &\in H_{cute}^{\dim Y_V}
        (Sh(U,Y_V),[\W_\Lambda^{\sf v}])[\pi],\\
   f' &\in H_{cute}^{\dim Y_V}
        (Sh(U,Y_{-V}),[\W_{\Lambda^\flat}^{\sf v}])[\pi^\vee]
\end{aligned}
\]
such that $[f,F_\infty(f')]_{\rm Ser}\ne 0$. We define the
\textbf{antiholomorphic arithmetic automorphic period} by
\begin{equation}
   B(\pi)=[f,F_\infty(f')]_{\rm Ser}.
\end{equation}
By \cite[(3.10)--(3.11)]{harrisunitaryshimura}, changing the pair
$(f,f')$ multiplies this value by an element of $E(\pi)^\times$,
provided that the new pairing is also non-zero. Taking Galois
conjugates as above gives the family
$\bigl(B({}^{\sigma}\pi)\bigr)_{\sigma\in{\rm Aut}(\C)}$.

\section{Arithmetic Automorphic periods and the conjecture}

\subsection{CM periods}\label{section CM periods}
Let $(T,h)$ be a Shimura datum where $T$ is a torus defined over $\Q$ and $h:Res_{\C/\R}\mathbb{G}_{m,\C}\rightarrow T_{\R}$ a homomorphism satisfying the axioms defining a Shimura variety. Such pair is called a \textbf{special} Shimura datum. Let $Sh(T,h)$ be the associated Shimura variety and $E(T,h)$ be its reflex field.\\

For an algebraic Hecke character $\chi$ of $T(\AQ)$, we let $E_T(\chi)$ be the number field generated by the values of $\chi_f$, $E(T,h)$ and $F^{\mathrm{Gal}}$. We assume that $\chi$ is \textbf{motivic} in the sense that its restriction to a $\Q$-anisotropic subtorus which splits over $\R$ is trivial. We may define a \textbf{CM-period} $p(\chi,(T,h))\in \C^{\times}$. It is defined as the ratio between a certain de Rham-rational vector and a certain Betti-rational vector inside the cohomology of the Shimura variety with coefficients in a local system. As such, it is well-defined modulo $E_T(\chi)^{\times}$. \\

Recall the $\sigma$-twisted Shimura datum, $({}^\sigma T,{}^\sigma h)$, $\sigma\in {\rm Aut}(\C)$, cf.\ \cite{milne}, II.4, \cite{langlands}. By taking ${\rm Aut}(\C)$-conjugates of the aforementioned rational vectors, we can define the family $\{p({}^\sigma\chi,({}^\sigma T,{}^\sigma h))\}_{\sigma\in {\rm Aut}(\C)}$, such that if $\sigma$ fixes $E_{T}(\chi)$ then $p({}^\sigma\chi,({}^\sigma T,{}^\sigma h))=p(\chi,(T,h))$. In particular, in view of Remark \ref{rem:Ealg}, $\{p({}^\sigma\chi,({}^\sigma T,{}^\sigma h))\}_{\sigma\in {\rm Aut}(\C)}$ can be considered as an element in $\C^{|J_{E_T(\chi)}|}\cong E_T(\chi)\otimes_\Q\C$. \\

Suppose that we have two tori $T$ and $T'$ both endowed with a Shimura datum $(T,h)$ and $(T',h')$. Let $u:(T',h')\rightarrow (T,h)$ be a map between the Shimura data. Let $\chi$ be a motivic algebraic Hecke character of $T(\AQ)$. We put $\chi':=\chi\circ u$ an algebraic Hecke character of $T'(\AQ)$. Since both the Betti structure and the de Rham structure commute with the pullback map on cohomology, we have the following proposition:

\begin{prop}\label{propgeneral}
Let $\chi$, $(T,h)$ and $\chi'$, $(T',h')$ be as above. We have:
\begin{equation}\nonumber
p(\chi,(T,h))\sim_{E_T(\chi)E_{T'}(\chi')} p(\chi',(T',h')) 
\end{equation}
and the relation is equivariant under the action of $\operatorname{Aut}(\C)$.
\end{prop}

\begin{rem}
In Proposition $1.4$ of \cite{harrisunitary}, the relation is up to $\operatorname{Aut}(\C/E(T,h))$-equivariance. It still holds under $\operatorname{Aut}(\C)$ once we also involve the Galois twist of the Shimura variety (see the paragraph after Proposition $1.8.1$ of \textit{loc.cit}).
\end{rem}

Recall that $F$ is a CM field. Let $\Psi$ be a subset of $J_{F}$ such that $\Psi\cap \overline{\Psi}=\varnothing$. We can define a Shimura datum $(T_{F},h_{\Psi})$ where $T_{F}:=Res_{F/\Q}\mathbb{G}_{m,F}$ is a torus and $h_{\Psi}:Res_{\C/\R}\mathbb{G}_{m,\C} \rightarrow T_{F,\R}$ is a homomorphism such that over $\sigma\in J_{F}$, the Hodge structure induced on $F$ by $h_{\Psi}$ is of type $(-1,0)$ if $\sigma\in \Psi$, of type $(0,-1)$ if $\sigma\in \overline{\Psi}$, and of type $(0,0)$ otherwise. \\

Let $\chi$ be an algebraic Hecke character of $F$. Write $\chi_{\imath}=z^{a_{\imath}}\overline{z}^{b_{\imath}}$ for $a_{\imath},b_{\imath}\in \Z$ at $\imath\in J_{F}$. We know that $\chi$ is motivic if and only if $a_{\imath}+b_{\imath}$ is independent of $\imath$ (cf. section 1.1 of \cite{harrisunitary}). We define $p_{F}(\chi,\Psi):=p(\chi,(T_{F},h_{\Psi}))$ and we call it a \textbf{CM period}. Sometimes we write $p(\chi,\Psi)$ instead of $p_{F}(\chi,\Psi)$ if there is no ambiguity concerning the base field $F$.

\begin{ex}
Let $\imath\in J_F$. Then
\[
p(\|\cdot\|_{\Acm},\imath)\sim_{\Q}(2\pi i)^{-1},
\]
and this relation is equivariant under the action of
$\operatorname{Aut}(\C/F^{\mathrm{Gal}})$.
See \cite[Lemma~1.8.3]{harrisunitary}.

As Shih-Yu Chen pointed out to me, an additional sign is needed
to obtain full $\operatorname{Aut}(\C)$-equivariance.
We shall include the precise formula in our future joint work.
\end{ex}

\begin{prop}\label{propCM}

Let $\chi$, $\chi_1$ and $\chi_2$ be motivic algebraic Hecke characters of $F$. Let $\Psi$ be a subset of $J_{F}$ such that $\Psi\cap \overline{\Psi}=\varnothing$. We take $\Psi=\Psi_{1}\sqcup\Psi_{2}$ a partition of $\Psi$. 

 We then have:
\begin{eqnarray}\label{charmulti}
&p(\chi_{1}\chi_{2}, \Psi) \sim _{E(\chi_{1})E(\chi_{2})} p(\chi_{1}, \Psi)p(\chi_{2}, \Psi).&
\\ \label{separateCMtype}
&p(\chi, \Psi_{1}\sqcup\Psi_{2})\sim _{E(\chi) } p(\chi, \Psi_{1})p(\chi,\Psi_{2}).&
\\
&p(\chi, \Psi) \sim _{E(\chi)} p(\bar{\chi},\bar{\Psi}).&
\end{eqnarray}
All the relations are equivariant under the action of $\operatorname{Aut}(\C/F^{\mathrm{Gal}})$.
\end{prop}

\begin{proof}
All the equations in Proposition \ref{propCM} come from Proposition \ref{propgeneral} by certain maps between Shimura data as follows:
\begin{enumerate}
\item The diagonal map $ (T_{F},h_{\Psi})\rightarrow (T_{F}\times T_{F},h_{\Psi}\times h_{\Psi})$ pulls $(\chi_{1},\chi_{2})$ back to $\chi_{1}\chi_{2}$.
\item The multiplication map $T_{F} \times T_{F} \rightarrow T_{F}$ sends $h_{\Psi_{1}}$, $h_{\Psi_{2}}$ to $h_{\Psi_{1}\sqcup \Psi_{2}}$.
\item The Galois action $\theta: T_{F}\rightarrow T_{F}$ sends $h_{\Psi}$ to $h_{\Psi^{\theta}}$.
\end{enumerate}
\end{proof}

For a motivic algebraic Hecke character $\chi$ of $F$, we say $\chi$ is moreover \textbf{critical} if $a_{\imath}\neq b_{\imath}$ for all $\imath\in J_{F}$. In this case, we define a CM type:
$$\Phi_{\chi}:=\{\imath \in J_{F}, a_{\imath}<b_{\imath}\}.$$

The special values of an $L$-function for a critical Hecke character over a CM field can be interpreted in terms of CM periods. The following theorem is proved by Blasius. We state it as in Proposition $1.8.1$ in \cite{harrisunitary} where $\omega$ should be replaced by $\check{\omega}:=\omega^{-1,c}$ (for this erratum, see the notation and conventions part on page $82$ in the introduction of \cite{harris97}),

\begin{thm}\label{blasius}

Let $\chi$ be a motivic critical algebraic Hecke character of $F$. For $m$ a critical value of $\chi$ in the sense of Deligne (cf. \cite{deligne79}, see also section \ref{motivic}), we have
\begin{equation}\nonumber
L^{S}(m,\chi) \sim_{E(\chi)} (2\pi i)^{md}p(\widecheck{\chi},\Phi_{\chi})
\end{equation}
equivariant under action of $\operatorname{Aut}(\C/F^{\mathrm{Gal}})$.
\end{thm}

\begin{rem}\label{criticalforcharacter}
We write $w=-a_{\imath}-b_{\imath}$ for the (motivic) weight of $\chi$, which is the inverse of the motivic weight used in \cite{harrisunitary} and \cite{harrisunitaryshimura}. An integer $m$ is critical for $\chi$ if 
\begin{equation}
-\min_{\imath}\{ \mid \tfrac{w}{2} +a_{\imath} \mid\} +\tfrac{w}{2} < m\leq \min_{\imath}
\{ \mid \tfrac{w}{2} +a_{\imath} \mid \} +\tfrac{w}{2} .
\end{equation}
\end{rem}

\bigskip

\subsection{Arithmetic automorphic periods and the conjecture}\label{sectionaap}

  Let $\Pi$ be a conjugate self-dual cohomological cuspidal representation of $\operatorname{GL}_{n}(\A_F)$.

\begin{hyp}\label{descent}
If $n$ is even, we assume that moreover $\Pi_v$ is square-integrable at a non-archimedean place $v$ of $F^+$, which is not split in $F$.
\end{hyp}

Then we have:

\begin{prop}

For each $I=(I(\imath))_{\imath\in \Sigma}\in \{0,1,\cdots,n\}^{\Sigma}$ there is a unitary group $U_I$ over $F^{+}$ as in \S \ref{unitary} of signature $(n-I_\imath,I_\imath)$ at $\imath\in \Sigma$ such that $\Pi^{\vee}$ descends by base change to $\pi_{I}$, a cohomological tempered square-integrable automorphic representation of $U_I(\Atr)$ such that $\pi_{I,\infty}$ is antiholomorphic.
\end{prop}

 In particular, $\pi_{I}$ satisfies the conditions in Lemma \ref{cuterep} and its Galois twists are well-defined. Moreover, by Lemma \ref{cuterep} we know that all the Galois twists of $\pi_{I}$ are also antiholomorphic.
 
 We refer to \cite{mokendoscopic, KMSW}, in which (as in Arthur's earlier work \cite{arthur}) the representation $\Pi^\vee$ plays the role of the global Arthur-parameter for the square-integrable automorphic representation $\pi_I$ of $U_I(\A_{F^+})$.
\begin{rem}
For historical reasons, we descend $\Pi^{\vee}$ but not $\Pi$ itself. See also section $3.3$ of \cite{GHL25}.
\end{rem}

\begin{df}(The coefficients field)
We define $E(\Pi)$ to be the compositum of all $E(\pi_{I})$, for $I\in \{0,1,\cdots,n\}^{\Sigma}$. By Lemma $3.9$ of \cite{GHL25}, we know that $E(\Pi)$ contains $\Q(\Pi_{f})$.
\end{df}

\begin{df}(The \textbf{global arithmetic automorphic periods})
For each $I\in \{0,1,\cdots,n\}^{\Sigma}$, we define the $\operatorname{Aut}(\C)$-family
\begin{equation}(P^{(I)}({}^{\sigma}\Pi))_{\sigma\in Aut(\C)}:=(B({}^{\sigma}\pi_{I})^{-1})_{\sigma\in Aut(\C)}.
\end{equation}
Similarly as before, we may consider this family as an element in $(E(\Pi)\otimes\C)^{\times}$.
\end{df}

We can now state the main conjecture of the paper, which is a generalization of Shimura's conjecture to higher ranks:

 \begin{conj}\label{factorization conjecture}
For each $\imath\in \Sigma$ and each $0\leq i\leq n$, there exists an $\operatorname{Aut}(\C)$-family of non-zero complex numbers $(P^{(i)}({}^\sigma \Pi,\imath))_{\sigma \in Aut(\C)}$ such that 

\begin{equation}
P^{(I)}(\Pi) \sim_{E(\Pi)} \prod\limits_{\imath\in\Sigma}P^{(I(\imath))}(\Pi,\imath)
\text{ for all }I=(I_\imath)_{\imath \in\Sigma}\in \{0,1,\cdots,n\}^{\Sigma}.
\end{equation} 
Moreover, this relation is equivariant under the action of $\operatorname{Aut}(\C)$.
  \end{conj}

  \begin{rem}
It is easy to see that such a factorization, if it exists, is not unique. Let $I_{n}$ be the signature $(0,n)$ at all archimedean places. Let $(c(n,\text{}^\sigma \imath))_{\sigma\in Aut(\C)}$, $\imath\in \Sigma$, be family of complex numbers such that $P^{(I_{n})}(\Pi)\sim_{E(\Pi)}\prod\limits_{\imath\in \Sigma} c(n,\text{}^\sigma \imath)$ and equivariant under Galois actions. Then, if such a factorization exists, there exists a unique factorization such that $P^{(n)}(\Pi,\imath)\sim_{E(\Pi)}c(n,\imath)$, equivariant under Galois actions, for each $\imath\in \Sigma$.

We shall specify $(c(n,\text{}^\sigma \imath))_{\sigma\in Aut(\C)}$ in \cite{guerberofflin} and \cite{GHL25}.

    \end{rem}

  The main result of this paper is the following:
  
\begin{thm}[Local arithmetic automorphic periods]\label{thm:artihap} 
Let $\Pi$ be a cohomological conjugate self-dual cuspidal automorphic representation of $\operatorname{GL}_{n}(\Acm)$, which satisfies Hypothesis \ref{descent} if $n$ is even. 
We assume that 
\begin{itemize}
\item either $\Pi$ is $5$-regular,
\item either $\Pi$ is $1$-regular, Hypothesis \ref{nonvanishing2} is verified. \end{itemize}
Then for each $\imath\in \Sigma$ and each $0\leq i\leq n$, there exists an $\operatorname{Aut}(\C)$-family of non-zero complex numbers $(P^{(i)}({}^\sigma \Pi,\imath))_{\sigma \in Aut(\C)}$, such that, for every $I\in\{0,1,\ldots,n\}^{\Sigma}$,

\begin{equation}\label{eq:splitting}
 P^{(I)}(\Pi) \sim_{E(\Pi)} \prod\limits_{\imath\in\Sigma}P^{(I_{\imath})}(\Pi,\imath).
 \end{equation}

Interpreted as families, all relations are equivariant under the action of ${\rm Aut}(\C/F^{\mathrm{Gal}})$. 
\end{thm}

\bigskip

\begin{hyp}\label{nonvanishing1}
For any conjugate self-dual algebraic character $\theta$ of
$(\cm\otimes\R)^\times$, there exists a conjugate self-dual algebraic
Hecke character $\chi$ with $\chi_\infty\cong\theta$ such that
\begin{itemize}
\item if $n$ is even, $\chi$ satisfies the local conditions in
Theorem~\ref{n*1} and $L(1/2,\Pi\otimes\chi)\neq 0$;
\item if $n$ is odd, $\chi\psi$ satisfies the local conditions in
Theorem~\ref{n*1} and $L(1/2,\Pi\otimes\chi\eta)\neq 0$.
\end{itemize}
\end{hyp}

\begin{rem}
 The non-vanishing Hypothesis $4.20$. $4.26$ and $4.29$ in \cite{grobnerlin} all depend only on $\Pi_{\infty}$. They all of the nature that there exist certain Hecke characters over with certain infinity type such that some central $L$-values related to these auxiliary Hecke characters are non-zero.
\end{rem}

\subsection{Relations between special values and arithmetic periods}

The following theorem follows from Theorem $7.1$ of \cite{harrisunitaryshimura}. See also Theorem 1 of \cite{guerbperiods} and Theorem 3.5.13 of \cite{harris97}:

\begin{thm}\label{unitarytheorem}
Let $U$ be a unitary group of signature $(r(\imath),s(\imath))$ at $\imath\in \Sigma$. Let $\pi \subset \A_{cute}(U)$ be an antiholomorphic irreducible representation, which contributes non-trivially to $H^{\dim Y_V}_{cute}([\W_\Lambda^{\sf v}])$ where $\Lambda=( \Lambda_{1}(v)\geq \Lambda_{2}(v)\geq \cdots \geq  \Lambda_{r(v)}(v);  \Lambda_{r(v)+1}(v)\geq  \Lambda_{r(v)+2}(v)\geq \cdots \geq  \Lambda_{n}(v))_{v\in S_{\infty}}$ is the highest weight of a finite dimensional representation of $K_{U,\infty}$. Assume moreover that the base change of $\pi$ to $\operatorname{GL}_n(\Acm)$ is cuspidal.

Let $\alpha$ be an algebraic motivic Hecke character of infinity type $(z^{-A(\imath_{v})}\overline{z}^{-B(\imath_{v})}))_{v\in S_{\infty}}$ and motivic weight $\nu$, i.e., $A_{\imath_v}+B_{\imath_v}=\nu$ for any $v\in S_{\infty}$. We assume that
$
\left.\frac{\alpha}{|\alpha|}\right|_{\mathbb A_{F^+}^{\times}}
=\varepsilon_F^\nu$. We also suppose that for some finite place $v$ of $F^{+}$ that does not split in $F$, $\left(\frac{\alpha}{|\alpha|}\right)_v$ does not belong
to the finite set in Theorem 3.4 of \cite{harrisunitaryperiod}. 

Then for any critical point $m\in \Z$ with $m\geq \frac{n+\nu}{2}$, we have:
$$L^{S}(m,\pi,St,\alpha)\sim_{E(\pi)E(\alpha)} (2\pi i)^{d(mn-\frac{n(n-1)}{2})}B(\pi)^{-1}\prod\limits_{\imath\in \Sigma}p(\alpha,\imath)^{-s(\imath)}p(\alpha,\overline{\imath})^{-r(\imath)}$$
provided that for all $v\in S_{\infty}$,

 \begin{equation} \label{inequality} \left\{ \begin{array}{rcl}
     -m+A(\imath_{v})- \Lambda_{1}(v)+s(v)\geq 0\text{ and }  \Lambda_{n}(v)+r(v)-m+B(\imath_{v})\geq 0& \mbox{if}
       & 1\leq r(\imath)\leq n-1 \\  -m+A(\imath_{v})- \Lambda_{1}(v)+s(v)\geq 0 & \mbox{if} & r(\imath)=n  
        \\   \Lambda_{n}(v)+r(v)-m+B(\imath_{v})\geq 0 & \mbox{if} & r(\imath)=0
              \end{array}\right.
               \end{equation}

Moreover, the relation is equivariant under the action of $\operatorname{Aut}(\C/F^{\mathrm{Gal}})$.
\end{thm}

\begin{rem}
The statement is different from Theorem $7.1$ of \cite{harrisunitaryshimura} in the following sense:
\begin{enumerate}
\item There are some extra terms in the original theorem, i.e., the discriminant of $F^{+}$ and the period of an Artin motive. We can ignore them here since they are both in $F^{\mathrm{Gal}}$, and we only consider relations under $\operatorname{Aut}(\C/F^{\mathrm{Gal}})$. We refer to the proof of Lemma $1.36$ of \cite{grobnerlin} for more details.
\item The restriction on $\alpha$ is not needed if $m$ is big enough. We write the strongest condition for $\alpha$ for all cases here, as it already suffices for our purposes.

\item We take this opportunity to correct a misprint in
\cite{harrisunitaryshimura}. More precisely, the indices
$a_\sigma$ and $b_\sigma$ should be interchanged in (4.8),
in the formula for the highest weight on page 234 preceding
(4.10), and consequently in the weight conditions in
Theorem~5.1 of the \textit{loc.~cit}.

Indeed, we fix an archimedean place and omit the index for
simplicity. We recall that in \cite[\S 3.3]{harris97},
the infinity type of $\alpha$ is assumed to be $z^\kappa$.
Since
\[
(z\overline{z})^m z^{-A}\overline{z}^{-B}
=(z\overline{z})^{m-B}z^{B-A},
\]
we need to replace $m$ and $\kappa$ in
\cite[(3.3.1) and (3.3.2)]{harris97} by $m-B$ and $B-A$
respectively. We hence obtain the following highest weight,
omitting the similitude factor:
\[
(m-A,\ldots,m-A;-m+B,\ldots,-m+B).
\]

Similarly, by Lemma~3.3.7 of \cite{harris97}, the weight
condition in Theorem~5.1 of \cite{harrisunitaryshimura}
should be
\[
(-m+A-c_r,\ldots,-m+A-c_1;
m-B+d_1,\ldots,m-B+d_s)
\]
where $c_1\geq\cdots\geq c_r\geq 0$ and
$d_1\geq\cdots\geq d_s\geq 0$.

We recall that the Serre dual of $[\W_\Lambda^{\sf v}]$
is $[\W_\Lambda]\otimes\Omega^{\dim Y_V}_{Sh(U,Y_V)}$,
whose highest weight at $v$ is
\[
(\Lambda_1(v)-s(v),\ldots,\Lambda_{r(v)}(v)-s(v);
\Lambda_{r(v)+1}(v)+r(v),\ldots,\Lambda_n(v)+r(v)).
\]

The conditions in our case then become:
\begin{equation}\label{inequality1}
 -m+A(\imath_v)-\Lambda_{r(v)}(v)+s(v)\geq\cdots\geq
 -m+A(\imath_v)-\Lambda_1(v)+s(v)\geq0
 \quad(r(v)>0),
\end{equation}
\begin{equation}\label{inequality2}
 \Lambda_{r(v)+1}(v)+r(v)-m+B(\imath_v)\geq\cdots\geq
 \Lambda_n(v)+r(v)-m+B(\imath_v)\geq0
 \quad(s(v)>0).
\end{equation}

We observe that, except for the final inequalities in the two chains, all the inequalities follow automatically from the ordering of $\Lambda$.\\

\end{enumerate}

\end{rem}

The above theorem implies that:

 \begin{thm}\label{n*1}
 
 Let $\Pi$ be a cohomological conjugate self-dual cuspidal automorphic representation of $\operatorname{GL}_{n}(\Acm)$, which satisfies Hypothesis \ref{descent} if $n$ is even. \\
 
  We denote the infinity type of $\Pi$ at $\imath\in \Sigma$ by $(z^{\alpha_{i}(\imath)}\overline{z}^{-\alpha_{i}(\imath)})_{1\leq i\leq n}$ with $\alpha_{i}(\imath)\in \Z+\tfrac{n-1}{2}$, $1\leq i\leq n$ and in decreasing order.\\

 Let $\eta$ be a motivic algebraic Hecke character of $F$ with infinity type $z^{\alpha(\imath)}\overline{z}^{\beta(\imath)}$ at $\imath\in \Sigma$ with motivic weight $w$, i.e., $\alpha(\imath)+\beta(\imath)=-w$ for all $\imath$. We assume that $\eta^c$ satisfies
the hypotheses on the twisting character in Theorem~\ref{unitarytheorem}.
We use this convention below when referring to the local conditions on
a twist of $\Pi$.\\

 We suppose that $\alpha(\imath)-\beta(\imath)+2\alpha_{i}(\imath)\neq 0$ for all $1\leq i\leq n$ and $\imath\in \Sigma$. We define $I:=I(\Pi,\eta)$ to be the map on $\Sigma$ which sends $\imath\in\Sigma$ to $I(\imath):=\#\{i\mid \alpha(\imath)-\beta(\imath)+2\alpha_{i}(\imath)<0\}$. \\
 
Let $m\geq \frac{1+w}{2}$ with $m\in \Z+\frac{n-1}{2}$. If $m$ is critical for $\Pi\otimes \eta$, we have:

\begin{equation}\label{main result CM}
L^{S}(m,\Pi\otimes \eta) \sim_{E(\Pi)E(\eta)} (2 \pi i)^{mnd} P^{(I(\Pi,\eta))}(\Pi) \prod\limits_{\imath\in\Sigma}p(\widecheck{\eta},\imath)^{I(\imath)}p(\widecheck{\eta},\overline{\imath})^{n-I(\imath)}.
\end{equation}
and the relation is equivariant under the action of $\operatorname{Aut}(\C/F^{\mathrm{Gal}})$.
 \end{thm}

\begin{proof}
Let $U$ be a unitary group over $F^{+}$ as before with signature $I=I(\Pi,\eta)$. We write $r(v):=n-I(\imath_{v})$ and $s(v):=I(\imath_{v})$ for all $v\in S_{\infty}$. We descend $\Pi^{\vee}$ to an antiholomorphic cohomological tempered square-integrable representation $\pi$ of $U_{I}(\Atr)$. Then $P^{(I(\Pi,\eta))}(\Pi) $ by definition is equal to $B(\pi)^{-1}$ up to multiplication by elements of $E(\Pi)^\times$.

We then have:
\begin{equation}
L^{S}(m,\Pi\otimes \eta) = L^{S}(m,\Pi^{c}\otimes \eta^{c})=L^{S}(m,\Pi^{\vee}\otimes \eta^{c})=L^{S}\left(m+\frac{n-1}{2},\pi,St ,\eta^{c}\right).
\end{equation}

It is enough to apply Theorem \ref{unitarytheorem} to the right-hand side.

Indeed, we know $\pi$ is cohomological with respect to a highest weight, denoted by $\lambda$; and $\pi$ contributes to the cute cohomology $H^{*}_{cute}([\W^{\sf v}_{\Lambda}])$ for a finite dimensional representation $\W_{\Lambda}$ of $K_{U,\infty}$. 

Since $\pi_\infty$ is antiholomorphic, by equation (\ref{antiholomorphicweight}), we know for any $v\in S_{\infty}$
\begin{equation}
   \Lambda_v=(\lambda_{s+1}(v),\ldots,\lambda_n(v)\,;\,
                \lambda_1(v),\ldots,\lambda_s(v)).
\end{equation}

Moreover, since the base change of $\pi$ is $\Pi^{c}$ whose infinity type is $(z^{-\alpha_{i}(\imath)}\overline{z}^{\alpha_{i}(\imath)})_{1\leq i\leq n}$, by equation (\ref{hw and it}), we have
$$
-\alpha_{n+1-j}(\imath_{v}):=\lambda_{j}(v)+\tfrac{n+1}{2}-j.
$$

We now verify that the condition, i.e. equation (\ref{inequality}), in Theorem \ref{unitarytheorem} is satisfied. Note that $\eta^{c}_{v}=z^{\beta(\imath_{v})}\bar{z}^{\alpha(\imath_{v})}$. The index $(A(\imath_{v}),B(\imath_{v}))$ in the previous theorem is equal to $(-\beta(\imath_{v}),-\alpha(\imath_{v}))$ for each $v\in S_{\infty}$, and the index $\nu$ in the previous theorem is equal to $w$.

More precisely, we shall verify that if $1\leq r(v)\leq n-1$, then
$$-m-\tfrac{n-1}{2}-\beta(\imath_v)-\Lambda_1(v)+s(v)\geq 0 \text{ and }
   \Lambda_n(v)+r(v)-m-\tfrac{n-1}{2}-\alpha(\imath_v)\geq 0.$$

Indeed, 
\begin{eqnarray}
&&-m-\frac{n-1}{2}-\beta(\imath_{v})-\Lambda_{1}(v)+s(v)\nonumber\\
&=& -m-\frac{n-1}{2}-\beta(\imath_{v})-\lambda_{s(v)+1}(v)+s(v) \nonumber\\
&=& -m-\frac{n-1}{2}-\beta(\imath_{v})+\alpha_{r(v)}(\imath_{v})+\frac{n+1}{2}-s(v)-1+s(v)\nonumber\\
&=& -m-\beta(\imath_{v})+\alpha_{r(v)}(\imath_{v})\nonumber\\
&=& -m+\frac{w}{2}+\frac{\alpha(\imath_{v})-\beta(\imath_{v})+2\alpha_{r(v)}(\imath_{v})}{2}.
\end{eqnarray}

Similarly, 
\begin{eqnarray}
&& \Lambda_{n}(v)+r(v)-m-\frac{n-1}{2}-\alpha(\imath_{v})\nonumber\\
&=& \lambda_{s(v)}(v)+r(v)-m-\frac{n-1}{2}-\alpha(\imath_{v})\nonumber\\
&=&-\alpha_{r(v)+1}(\imath_{v})-\frac{n+1}{2}+s(v)+r(v)-m-\frac{n-1}{2}-\alpha(\imath_{v})
\nonumber\\
&=& -\alpha_{r(v)+1}(\imath_{v})-m-\alpha(\imath_{v})\nonumber\\
&=& -m+\frac{w}{2}-\frac{\alpha(\imath_{v})-\beta(\imath_{v})+2\alpha_{r(v)+1}(\imath_{v})}{2}
\end{eqnarray}

Recall that $s(v):=\#\{i:\alpha(\imath_{v})-\beta(\imath_{v})+2\alpha_{i}(\imath_{v})<0\}$ and $\alpha_{1}(\imath_v)>\alpha_{2}(\imath_v)>\cdots >\alpha_{n}(\imath_v)$. Hence we have
$$\alpha(\imath_{v})-\beta(\imath_{v})+2\alpha_{r(v)}(\imath_{v})>0>\alpha(\imath_{v})-\beta(\imath_{v})+2\alpha_{r(v)+1}(\imath_{v}).$$

By Lemma \ref{criticalcondition}, since $m$ is critical for $L^{S}(m,\Pi\times\eta)$, we know for any $1\leq i\leq n$ and $v\in S_{\infty}$
$$-\mid \alpha_{i}(\imath_v)+\frac{\alpha(\imath_v)-\beta(\imath_v)}{2}\mid <m-\frac{w}{2}\leq \mid \alpha_{i}(\imath_v)+\frac{\alpha(\imath_v)-\beta(\imath_v)}{2}\mid .$$

In particular, we have 
$$m-\frac{w}{2}\leq \frac{\alpha(\imath_{v})-\beta(\imath_{v})+2\alpha_{r(v)}(\imath_{v})}{2}\text{ and }m-\frac{w}{2}\leq -\frac{\alpha(\imath_{v})-\beta(\imath_{v})+2\alpha_{r(v)+1}(\imath_{v})}{2}.$$

This proves both inequalities in \eqref{inequality} when $1\leq r(v)\leq n-1$.

In the cases $r(v)=0$ or $r(v)=n$ we only need to verify one of the two inequalities where the calculations are exactly the same.

It remains to verify that:
$p(\eta^{c},\imath)^{-s(\imath)}p(\eta^{c},\overline{\imath})^{-r(\imath)}\sim_{E(\eta)}p(\widecheck{\eta},\imath)^{s(\imath)}p(\widecheck{\eta},\overline{\imath})^{r(\imath)}$.

This is clear since $p(\eta^{c},\imath)^{-s(\imath)}\sim_{E(\eta)} p(\eta^{-1,c},\imath)^{s(\imath)}=p(\widecheck{\eta},\imath)^{s(\imath)}$ by Proposition \ref{propCM}.

\end{proof}

\begin{rem}

This is in fact an automorphic variant of Deligne's conjecture on critical values for $\operatorname{GL}_n\times \operatorname{GL}_1$. In \cite{linorsay} and \cite{harrislin}, we translate Deligne's original conjecture to this setting by relating arithmetic automorphic periods to arithmetic motivic periods. In \cite[Theorem~5.8]{GHL25}, we establish such relations under the regularity hypotheses of Theorem~5.6 and assuming Conjecture~4.16 of loc.~cit. The conjecture is now proved by F. Januszewski (\cite{Jan26}) by Hang Xue (\cite{Xue26}).

\end{rem}

\section{The Betti-Whittaker periods}

\subsection{The Betti-Whittaker periods of isobaric sum}\label{Eisenstein}
For cohomological cuspidal representations of $\operatorname{GL}_{n}(\AF)$, it is well-known that we can also attach two other rational structures over $\Q(\Pi)$, one is from the Betti cohomology of the locally symmetric space attached to $\operatorname{GL}_{n}$, the other one from the Whittaker model. The \textbf{Betti-Whittaker periods} measure the differences between two rational structures, and can be defined Galois equivariantly (cf. \cite{Har83} \cite{Hid94}, \cite{raghuramshahidi}).\\

The definition is generalized to tempered isobaric sums of cuspidal representations. We refer to \cite{mahnkopf05}, \cite{grobnerappendix} and \cite{grobnerlin}. The Betti-Whittaker period, in general, depends on the choice of certain archimedean classes. In \cite{grobnerlin}, we pinned down the archimedean choices such that the periods fit well in the calculation of special values of $L$-functions. In this paper, we adapt the definition in \cite{grobnerlin}. We also remark that in \cite{GHLR26}, we shall furthermore generalize the definition to nearly tempered isobaric sums.\\

Let $n=n_{1}+n_{2}+\cdots+n_{k}$ be a partition of positive integers and $\Pi_{i}$ be cohomological conjugate self-dual cuspidal representations of $\operatorname{GL}_{n_{i}}(\Acm)$ for $1\leq i\leq k$ respectively. We assume that $\Pi_{i}$ verifies Hypothesis \ref{descent} if $n_i$ is even.\\

Recall that $\eta$ is a conjugate self-dual Hecke character of $F$ with infinity type $z^{\tfrac12}\overline{z}^{-\tfrac12}$ at each place $\imath \in \Sigma$, and $\psi=\eta||\cdot ||^{1/2}$ is an algebraic motivic Hecke character.\\

For $1\leq i\leq k$, we define $e_{i}=0$ if $n_{i}\equiv n \pmod 2$; and $e_{i}=1$ if $n_{i}\not\equiv n \pmod 2$.\\

We define the \textbf{Eisenstein representation}
\begin{equation}\label{Eis}
\tau:=\tau(\Pi_{1},\Pi_{2},\cdots,\Pi_{k})=\Pi_{1}\eta^{e_{1}}\boxplus\Pi_{2}\eta^{e_{2}}\boxplus\cdots \boxplus \Pi_{k}\eta^{e_k}.
\end{equation}

It is easy to see that $\tau(\Pi_{1},\Pi_{2},\cdots,\Pi_{k})$ is conjugate self-dual and algebraic. We assume that the family $\{\Pi_{i}\}_{1\leq i\leq k}$ are pairwise inequivalent. Then the isobaric sum is fully induced. The argument is purely local: the parabolic induction from irreducible unitary representations over a local field is already irreducible. We refer to \cite{Ber84} and \cite{Jac77} for non-archimedean places, \cite{Vog86} for archimedean places and section $4.3.5$ of \cite{grobnerbook} for more details.\\

\begin{hyp}\label{hypothesisisobaric}
For each $1\leq i\leq k$ and $\imath\in \Sigma$, we write the infinity type of $\Pi_{i}$ at $\imath$ as $(z^{\alpha_{i,j}}\overline{z}^{-\alpha_{i,j}})_{1\leq j\leq n_{i}}$. We assume that all numbers $\{\alpha_{i,j}+e_{i}/2\}$, $1\leq i\leq k$, $1\leq j\leq n_{i}$ are different. Then $\tau$ is also cohomological.\\
\end{hyp}

In the following, we always assume an \textit{Eisenstein representation} is fully induced and cohomological. We define $E(\tau)$ to be the compositum of all $E(\Pi_{i})$, as well as $E(\psi)$ if there exists an integer $1\leq i\leq k$ such that $e_{i}=1$.\\

For such an Eisenstein representation $\tau$, the $\operatorname{Aut}(\C)$-family of (bottom degree) Betti-Whittaker period $(p({}^{\sigma} \tau))_{\sigma\in Aut(\C)}$ is defined in \cite{grobnerlin} (cf. Corollary $1.22$ of the \textit{loc.cit}). The number $p({}^{\sigma} \tau)$ only depends on $\sigma\mid_{E(\tau)}$, hence the $\operatorname{Aut}(\C)$-family $(p({}^{\sigma} \tau))_{\sigma\in Aut(\C)}$ can be considered as an element in $(E(\tau)\otimes \C)^{\times}$. \\

We remark that for an algebraic Hecke character $\chi$ of $\cm$, its Betti-Whittaker period 
$$p(\chi)\sim_{E(\chi)} 1$$
and is equivariant under the action of $\operatorname{Aut}(\C/F^{\mathrm{Gal}})$. (cf.\ \cite[Convention~1.24 and Lemma~1.25]{grobnerlin})

\subsection{Relations between special values and Betti-Whittaker periods}

It is known that Betti-Whittaker periods relate to special values of $L$-functions. We summarize some relations we need here.

\begin{thm}\label{isobaricWhittaker}
Let $\tau=\tau(\Pi_{1},\Pi_{2},\cdots,\Pi_{k})$ be an Eisenstein representation as in equation (\ref{Eis}). Then we have,
$$p(\tau) \sim_{E(\tau)}  \ \prod_{1\leq i \leq k} p(\Pi_i) \prod_{1\leq i < j \leq k} L^S(1,\Pi_i \eta^{e_{i}}\times(\Pi_j \eta^{e_{j}})^{\vee}),$$
and the relation is $\textrm{\emph{Aut}}(\C/F^{\mathrm{Gal}})$-equivariant.
\end{thm}

This is Corollary $2.13$ of \cite{grobnerlin}.\\\\

We now consider the Rankin-Selberg $L$-functions for $\operatorname{GL}_{n}(\Acm)\times \operatorname{GL}_{n-1}(\Acm)$. Let $\Pi$ be a cuspidal cohomological conjugate self-dual representation of $\operatorname{GL}_{n}(\Acm)$, and let $\tau$ be an Eisenstein representation of $\operatorname{GL}_{n-1}(\Acm)$ as in section \ref{Eisenstein}, which is in particular cohomological and conjugate self-dual.

For each $\imath\in \Sigma$, we write the infinity type of $\Pi$ (resp. $\tau$) at $\imath$ by $\{z^{\alpha_{i}(\imath)}\bar{z}^{-\alpha_{i}(\imath)}\}_{1\leq i\leq n}$ (resp. $\{z^{\beta_{j}(\imath)}\bar{z}^{-\beta_{j}(\imath)}\}_{1\leq j\leq n-1}$) with $\alpha_{1}(\imath)> \alpha_{2}(\imath)> \cdots >\alpha_{n}(\imath)$ (resp. $\beta_{1}(\imath)> \beta_{2}(\imath)> \cdots >\beta_{n-1}(\imath)$). \\\\

We say that the pair $(\Pi,\tau)$ is \textbf{balanced} if for all $\imath\in\Sigma$ we have:
\begin{equation}\label{balanced}
\alpha_{1}(\imath)> -\beta_{n-1}(\imath)>\alpha_{2}(\imath)>-\beta_{n-2}(\imath)>\cdots>\alpha_{n-1}(\imath)>-\beta_{1}(\imath)>\alpha_{n}(\imath)
\end{equation}

We remark that the condition \textit{balanced} was called \textit{good position} or \textit{piano} in some of our previous works. In the balanced case, the Rankin-Selberg integrals can be interpreted as a cohomological cup product at critical points. One can hence relate critical values with Whittaker periods. This was established in \cite{harrismotivic} and \cite{grobnerappendix} with an extra archimedean factor, and the archimedean factor is determined explicitly in Theorem A of \cite{grobnerlin}.\\

The period relation below, with the archimedean factor $p(m,\Pi_\infty,\tau_\infty)$,
is \cite[Theorem~1.45]{grobnerlin}. The non-central critical points used below lie to
the right of the center, in the range of absolute convergence. At the center,
the explicit evaluation of the archimedean factor uses the hypotheses recalled after the theorem.

 \begin{thm}\label{Whittaker period theorem CM}
 
 Let $(\Pi,\tau)$ be as above such that the pair is balanced. Let $m+\cfrac{1}{2}$ be critical for $\Pi\times \tau$ with $m\in \N$. There exists $\operatorname{Aut}(\C)$-family of non-zero complex numbers $\{p(m,\text{}^{\sigma}\Pi_{\infty},\text{}^{\sigma}\tau_{\infty})\}_{\sigma\in Aut(\C)}$ such that
\begin{equation}\label{CM Whittaker period}
L^{S}(\cfrac{1}{2}+m,\Pi\times \tau)\sim_{E(\Pi)E(\tau)} p(m,\Pi_{\infty},\tau_{\infty})p(\Pi)p(\tau)
\end{equation}
and is equivariant under the action of $\operatorname{Aut}(\C/F^{\mathrm{Gal}})$.\\
\end{thm}

\begin{rem}
\begin{enumerate}
\item There was a Gauss sum in the original statement of the theorem. It can be removed when $\tau$ is conjugate self-dual (see Remark $1.46$ of \cite{grobnerlin}).

\item One of the main results of \cite{grobnerlin} is to calculate the archimedean factor $p(m,\Pi_{\infty},\tau_{\infty})$ explicitly. More precisely, Corollary~4.30 in \cite{grobnerlin} shows that
$$p(m,\Pi_{\infty},\tau_{\infty})\sim_{E(\Pi)E(\tau)} (2\pi i)^{mdn(n-1)-\frac{1}{2}d(n-1)(n-2)}  $$
provided either $m\neq 0$, either $m=0$ and we assume Hypotheses~4.20 and~4.26 of loc.~cit. for the respective
infinity types whenever the corresponding weight is not sufficiently regular, and Hypothesis~4.29 for the pair.
 \end{enumerate}
\end{rem}

\subsection{Relation of the Whittaker period and arithmetic periods}

\begin{thm}\label{relation Whittaker}\label{main step for factorization}
 Let $\Pi$ be a cohomological conjugate self-dual cuspidal automorphic representation of $\operatorname{GL}_{n}(\Acm)$, which satisfies Hypothesis \ref{descent} if $n$ is even. \\
 
 For $1\leq u\leq n-1$, let $I_{u}$ be a map from $\Sigma$ to $\{1,\cdots,n-1\}$ such that for any $\imath\in \Sigma$, each number inside $\{1,2,\cdots,n-1\}$ appears exactly once in the set $\{I_{u}(\imath)\}_{1\leq u\leq n-1}$. 

If $\Pi$ is $2$-regular, or if $\Pi$ satisfies Hypothesis \ref{nonvanishing1}, then there exists a family of non-zero complex numbers $\{p(\text{}^{\sigma}\Pi_{\infty})\}_{\sigma\in Aut(\C)}$ such that 
 \begin{equation}\label{Whittaker period whole formula}
 p(\Pi)\sim_{E(\Pi)} p(\Pi_{\infty})\prod\limits_{1\leq u\leq n-1} P^{(I_{u})}(\Pi)
  \end{equation}

and the relation is equivariant under the acton of $\operatorname{Aut}(\C/F^{\mathrm{Gal}})$.
\end{thm}

\begin{proof}
For $n=1$, the product is empty and we may take $p(\Pi_\infty)=1$ by
\cite[Convention~1.24 and Lemma~1.25]{grobnerlin}. We now assume $n\geq2$.

We write the infinity type of $\Pi$ at $\imath\in \Sigma$ as $(z^{\alpha_{i}(\imath)}\bar{z}^{-\alpha_{i}(\imath)})$ with $\alpha_{1}(\imath)>\alpha_{2}(\imath)>\cdots >\alpha_{n}(\imath)$. \\

Let us assume at first that $n$ is even. Then for all $\imath$ and $i$, we have $\alpha_{i}(\imath)\in \Z+\frac{1}{2}$.\\

Let $\imath\in\Sigma$. For each $1\leq u\leq n-1$, we choose an integer $k_u(\imath)\in\mathbb{Z}$ lying strictly between $-\alpha_{n-I_u(\imath)}(\imath)$ and $-\alpha_{n-I_u(\imath)+1}(\imath)$.\\

If $\Pi$ is moreover $2$-regular, then $\alpha_{i}(\imath)-\alpha_{i+1}(\imath)\geq 3$ for any $1\leq i\leq n-1$ and $\imath\in \Sigma$, we may let $k_u(\imath)$ at distance at least $3/2$ from each endpoint. Namely, we have
\begin{equation}\label{criticalequation}
\alpha_{n-I_{u}(\imath)}(\imath)+k_{u}(\imath)\geq 3/2\text{ and } -k_{u}(\imath)-\alpha_{n-I_{u}(\imath)+1}(\imath)\geq 3/2.
\end{equation}

It is easy to see that $I_{u}(\imath)=\#\{i\mid-\alpha_{i}(\imath)> k_{u}(\imath)\}$. The condition on $I_{u}$ implies that for all $\imath\in\Sigma$, the numbers $\{k_{u}(\imath)\mid 1\leq u\leq n-1\}$ lie in the $n-1$ gaps between $-\alpha_{n}(\imath)>-\alpha_{n-1}(\imath)>\cdots>-\alpha_{1}(\imath)$.\\

For $1\leq u \leq n-1$, let $\chi_{u}$ be an algebraic conjugate self-dual Hecke character of $F$ with infinity type $z^{k_{u}(\imath)}\overline{z}^{-k_{u}(\imath)}$ at $\imath\in \Sigma$. By twisting finite order characters, we may assume that all $\chi_{u}$ satisfy the local conditions in Theorem \ref{n*1}. If $\Pi$ satisfies Hypothesis \ref{nonvanishing1}, we may assume further more that $L(1/2,\Pi\otimes \chi_{u})\neq 0$.\\

 By the construction, $(\chi_{1},\cdots,\chi_{n-1})$ verifies Hypothesis \ref{hypothesisisobaric}.  Let $\tau:=\tau(\chi_{1},\chi_{2},\cdots \chi_{n-1})=\chi_{1} \boxplus \chi_{2}\boxplus\cdots\boxplus \chi_{n-1}$ be the Eisenstein representation as in section \ref{Eisenstein}.\\

Then the pair $(\Pi,\tau)$ is balanced. Moreover, we may always take $m\in\Z$ such that $m+1/2$ is critical for  $L^{S}(s,\Pi\times \tau)$ with $L^{S}(m+1/2,\Pi\times \tau)\neq 0$. Indeed, if $\Pi$ is $2$-regular, by Lemma \ref{criticalcondition} and equation \ref{criticalequation}, we know the point $3/2$ in the absolute convergent range is already critical for $L^{S}(s,\Pi\times \tau)$. In this case, we take $m=1$. If $\Pi$ satisfies Hypothesis \ref{nonvanishing1}, we simply take $m=0$.\\

By Theorem \ref{Whittaker period theorem CM}, we have
 \begin{equation}\label{CM Whittaker period 1}
L^{S}(\cfrac{1}{2}+m,\Pi\times\tau)\sim_{E(\Pi)E(\tau)} p(m,\Pi_{\infty},\tau_{\infty})p(\Pi)p(\tau).
\end{equation}

Since $\tau$ is the Langlands sum of $\chi_{u}$, $1\leq u\leq n-1$, we have \begin{equation}\nonumber L^{S}(\cfrac{1}{2}+m,\Pi\times\tau) =\prod\limits_{1\leq u\leq n-1}L^{S}(\cfrac{1}{2}+m,\Pi\times \chi_{u}).
 \end{equation}
  We then apply Theorem \ref{n*1} to the right hand side and get:
 \begin{eqnarray}
 &&L^{S}(\cfrac{1}{2}+m,\Pi\times\tau) =\prod\limits_{1\leq u\leq n-1}L^{S}(\cfrac{1}{2}+m,\Pi\times \chi_{u})\nonumber\\
 &\sim_{E(\Pi)E(\tau)}&\prod\limits_{1\leq u\leq n-1}[(2\pi i)^{d(m+\frac{1}{2})n}P^{(I(\Pi,\chi_{u}))}(\Pi)\prod\limits_{\imath\in\Sigma}p(\widecheck{\chi_{u}},\imath)^{I_{u}(\imath)} p(\widecheck{\chi_{u}},\overline{\imath})^{n-I_{u}(\imath)} ]\nonumber
 \end{eqnarray}
Recall that $I(\Pi,\chi_{u})(\imath)=\#\{i\mid-\alpha_{i}(\imath)> k_{u}(\imath)\}$ for any $\imath\in\Sigma$ and $1\leq u\leq n-1$. Hence $I(\Pi,\chi_{u})=I_u$.\\
 
 Note that $\chi_{u}$ is conjugate self-dual, we have $p(\widecheck{\chi_{u}},\overline{\imath})\sim_{E(\tau)}p(\widecheck{\chi_{u}^{c}},\imath)\sim_{E(\tau)}p(\widecheck{\chi_{u}^{-1}},\imath)\sim_{E(\tau)}p(\widecheck{\chi_{u}},\imath)^{-1}$. We deduce that:
 
 \begin{equation}\label{the left hand side step 1}
L^{S}(\cfrac{1}{2}+m,\Pi\times\tau) \sim_{E(\Pi)E(\tau)} (2\pi i)^{d(m+\frac{1}{2})n(n-1)}\prod\limits_{1\leq u\leq n-1} [P^{(I_{u})}(\Pi)\prod\limits_{\imath\in\Sigma}p(\widecheck{\chi_{u}},\imath)^{2I_{u}(\imath)-n}  ]\end{equation}

\medskip
 
 We now examine the right hand side of equation \ref{CM Whittaker period 1}. By Theorem \ref{isobaricWhittaker}, we have:
 $$p(\tau)\sim_{E(\tau)}\prod\limits_{1\leq i<j\leq n-1}L^S(1,\chi_{i}\chi_{j}^{-1}).$$

 By Blasius's result, we have:
 \begin{equation}\nonumber
 L^{S}(1,\chi_{u}\chi_{v}^{-1}) \sim_{E(\tau)} (2\pi i)^{d}\prod\limits_{\imath\in\Sigma} p(\widecheck{\chi_{u}\chi_{v}^{-1}},\imath')
 \end{equation}
 
 where the embedding $\imath'$ is defined as follows:
 if $k_{u}(\imath)<k_{v}(\imath)$ then $\imath'=\imath$ and $p(\widecheck{\chi_{u}\chi_{v}^{-1}},\imath') \sim_{E(\tau)} p(\widecheck{\chi_{u}},\imath) p(\widecheck{\chi_{v}},\imath)^{-1}$; otherwise $\imath'=\overline{\imath}$ and
$
p(\widecheck{\chi_{u}\chi_{v}^{-1}},\imath')\sim_{E(\tau)}  p(\widecheck{\chi_{u}},\imath)^{-1}p(\widecheck{\chi_{v}},\imath)
$.\\

 Therefore, the Whittaker period
 \begin{equation}\label{the right hand side step 1}
  p(\tau)\sim_{E(\tau)}(2\pi i)^{\frac{d(n-1)(n-2)}{2}}\prod\limits_{1\leq u\leq n-1}\prod\limits_{\imath\in \Sigma} p(\widecheck{\chi_{u}},\imath)^{\#\{1\leq u'\leq n-1\mid k_{u'}(\imath)>k_{u}(\imath)\}-\#\{1\leq u'\leq n-1\mid k_{u'}(\imath)<k_{u}(\imath)\}}
 \end{equation}
 
 We know $\#\{u'\mid k_{u'}(\imath)<k_{u}(\imath)\}=n-2-\#\{u'\mid k_{u'}(\imath)>k_{u}(\imath)\}$.\\
 
Recall that the numbers $\{k_{u'}(\imath)\mid 1\leq u'\leq n-1\}$ lie in different gaps between $\{-\alpha_{i}(\imath)\mid 1\leq i\leq n\}$. We have $$\#\{u'\mid k_{u'}(\imath)>k_{u}(\imath)\}=\#\{i\mid -\alpha_{i}(\imath)>k_{u}(\imath)\}-1=I_{u}(\imath)-1.$$\\

 Therefore, 
 \begin{equation}\label{the right hand side step 2}
 \#\{u'\mid k_{u'}(\imath)>k_{u}(\imath)\}-\#\{u'\mid k_{u'}(\imath)<k_{u}(\imath)\}=2I_{u}(\imath)-n
 \end{equation}
 
 \medskip

 We compare equations (\ref{CM Whittaker period 1}), (\ref{the right hand side step 1}) and (\ref{the right hand side step 2}), and get \begin{equation}
 L^{S}(\cfrac{1}{2}+m,\Pi\times\tau)\sim_{E(\Pi)E(\tau)} p(m,\Pi_{\infty},\tau_{\infty})p(\Pi)(2\pi i)^{\frac{d(n-1)(n-2)}{2}}\prod\limits_{1\leq u\leq n-1}\prod\limits_{\imath\in \Sigma} p(\widecheck{\chi_{u}},\imath)^{2I_{u}(\imath)-n}.
 \end{equation}
 
 For each $\imath\in\Sigma$, we fix once and for all one weight in each
of the $n-1$ gaps, subject to the conditions above. Thus the value of
$k_u(\imath)$ depends only on $\imath$ and $I_u(\imath)$. When $n$ is
odd, we make the same choice with $k_u(\imath)+1/2$ in the gap, as
below. We fix $m$ as above and define:

$$p(\Pi_{\infty}):=p(m,\Pi_{\infty},\tau_{\infty})^{-1}(2\pi i)^{d(m+\frac{1}{2})n(n-1)-\frac{d(n-1)(n-2)}{2}}.$$

Finally, we compare the above equation with equation (\ref{the left hand side step 1}), notice that all $L$-values above are non-zero, and deduce that
 \begin{equation}\label{whittakerrelation}
 p(\Pi)\sim_{E(\Pi)E(\tau)}p(\Pi_{\infty})\prod\limits_{1\leq u\leq n-1}P^{(I_{u})}(\Pi).
 \end{equation}
 
Note that $F^{\mathrm{Gal}}\subseteq E(\Pi)$, we can reduce $E(\Pi)E(\tau)$ to $E(\Pi)$ by the minimizing lemma. All equations above are equivariant under $\operatorname{Aut}(\C/F^{\mathrm{Gal}})$.\\
 
 \bigskip
 
 When $n$ is odd, the calculation is quite similar. The only difference is that we need to twist the algebraic characters $\chi_{u}$ by $\eta$ to get an algebraic $\operatorname{GL}_{n-1}$-representation by induction. We summarize the main constructions and calculations here.\\

 First of all, we notice that in this case, the parameters $\alpha_{i}(\imath)$ are integers.  \\
 
 Let $\imath\in\Sigma$. For each $1\leq u\leq n-1$, we may choose an integer $k_u(\imath)\in\mathbb{Z}$ such that $k_u(\imath)+1/2$ lies strictly between $-\alpha_{n-I_u(\imath)}(\imath)$ and $-\alpha_{n-I_u(\imath)+1}(\imath)$. If $\Pi$ is moreover $2$-regular, we may choose them at a distance of at least $3/2$ from each endpoint. 
 
We still have $I_{u}(\imath)=\#\{i\mid-\alpha_{i}(\imath)> k_{u}(\imath)\}$, and the numbers $\{k_{u}(\imath)+1/2 \mid 1\leq u\leq n-1\}$ lie in the $n-1$ gaps between $-\alpha_{n}(\imath)>-\alpha_{n-1}(\imath)>\cdots>-\alpha_{1}(\imath)$.\\

For $1\leq u \leq n-1$, let $\chi_{u}$ be an algebraic conjugate self-dual Hecke character of $F$ with infinity type $z^{k_{u}(\imath)}\overline{z}^{-k_{u}(\imath)}$ at $\imath\in \Sigma$. By twisting finite order characters, we may assume that all $\chi_{i}\psi$ satisfy the local conditions in Theorem \ref{n*1}. If $\Pi$ satisfies Hypothesis \ref{nonvanishing1}, we may assume further more that $L(1/2,\Pi\otimes \chi_{u}\eta)\neq 0$.\\

We define the Eisenstein representation $\tau:=\tau(\chi_{1},\chi_{2},\cdots \chi_{n-1})=\chi_{1}\eta \boxplus \chi_{2}\eta \boxplus\cdots\boxplus \chi_{n-1}\eta $.\\

Then the pair $(\Pi,\tau)$ is balanced. Moreover, we may always take $m\in\Z$ such that $m+1/2$ is critical for  $L^{S}(s,\Pi\times \tau)$ with $L^{S}(m+1/2,\Pi\times \tau)\neq 0$. Indeed, if $\Pi$ is $2$-regular, by Lemma \ref{criticalcondition} and equation \ref{criticalequation}, we know the point $3/2$ in the absolute convergent range is already critical for $L^{S}(s,\Pi\times \tau)$. In this case, we take $m=1$. If $\Pi$ satisfies Hypothesis \ref{nonvanishing1}, we simply take $m=0$.

By Theorem \ref{Whittaker period theorem CM}, we have
 \begin{equation}\label{CM Whittaker period 2}
L^{S}(\cfrac{1}{2}+m,\Pi\times\tau)\sim_{E(\Pi)E(\tau)}p(m,\Pi_{\infty},\tau_{\infty})p(\Pi)p(\tau).
\end{equation}

 Applying Theorem \ref{n*1}, we get
 \begin{eqnarray}
 &&\nonumber L^{S}(\cfrac{1}{2}+m,\Pi\times\tau) =\prod\limits_{1\leq u\leq n-1}L^{S}(\cfrac{1}{2}+m,\Pi\times \chi_{u}\eta)=\prod\limits_{1\leq u\leq n-1}L^{S}(m,\Pi\times \chi_{u}\psi)\nonumber\\\nonumber
 & \sim_{E(\Pi)E(\tau)}& (2\pi i)^{dmn(n-1)}\prod\limits_{1\leq u\leq n-1} [P^{(I(\Pi,\chi_{u}\psi))}(\Pi)\prod\limits_{\imath\in\Sigma}p(\widecheck{\chi_{u}},\imath)^{2I_{u}(\imath)-n}  ]\times\\\nonumber
&&\prod\limits_{\imath\in\Sigma}(p(\widecheck{\psi},\imath)^{\sum\limits_{1\leq u\leq n-1}I_{u}(\imath)}p(\widecheck{\psi}^{c},\imath)^{\sum\limits_{1\leq u\leq n-1}(n-I_{u}(\imath))}) \\
& \sim_{E(\Pi)E(\tau)}& (2\pi i)^{d(m+\frac{1}{2})n(n-1)}\prod\limits_{1\leq u\leq n-1}[P^{(I_{u})}(\Pi)\prod\limits_{\imath\in\Sigma}p(\widecheck{\chi_{u}},\imath)^{2I_{u}(\imath)-n}]
 \end{eqnarray} 
 
 The last equation is due to the fact that $\sum\limits_{1\leq u\leq n-1}I_{u}(\imath)=\cfrac{n(n-1)}{2}$, $\sum\limits_{1\leq u\leq n-1}(n-I_{u}(\imath))=\cfrac{n(n-1)}{2}$, and 

$$ \prod\limits_{\imath\in\Sigma}(p(\widecheck{\psi},\imath)^{n(n-1)/2}p(\widecheck{\psi}^{c},\imath)^{n(n-1)/2})
\sim_{E(\psi)} \prod\limits_{\imath\in\Sigma}p(\widecheck{\psi\psi^{c}},\imath)^{\frac{n(n-1)}{2}} \sim_{E(\psi)}  \prod\limits_{\imath\in\Sigma}p(||\cdot||_{\AF}^{-1},\imath)^{\frac{n(n-1)}{2}} \sim_{E(\psi)} (2\pi i)^{\frac{dn(n-1)}{2}}.$$

\medskip
 
We apply Theorem \ref{isobaricWhittaker} to the right-hand side of equation (\ref{CM Whittaker period 2}). Since $\eta$ is conjugate self-dual, we still have
 $$p(\tau)\sim_{E(\tau)}\prod\limits_{1\leq i<j\leq n-1}L^S(1,\chi_{i}\chi_{j}^{-1}).$$
  
  The remaining calculation is the same as the even case.

\end{proof}

\begin{rem}
\begin{enumerate}
\item For fixed $I_1,\ldots,I_{n-1}$, the relation
\eqref{whittakerrelation}, after reduction to $E(\Pi)$, determines
$p(\Pi_\infty)$ up to $E(\Pi)^\times$.
\item If $\Pi$ is $2$-regular then we can directly apply Theorem $A$ in \cite{grobnerlin} and get  \begin{equation}\label{Whittaker period whole formula 1}
 p(\Pi)\sim_{E(\Pi)} (2\pi i)^{\frac{1}{2}dn(n-1)}\prod\limits_{1\leq u\leq n-1} P^{(I_{u})}(\Pi).
  \end{equation}
  
  In general, the above equation still holds if $\Pi$ satisfies Hypotheses $(4.20)$, $(4.26)$ and $(4.29)$ in \cite{grobnerlin}.
\end{enumerate}
\end{rem}

\bigskip

\section{The proof}

The key observation behind our proof is that the factorization in Conjecture \ref{factorization conjecture} is really a statement about the relations among the arithmetic automorphic periods. Indeed, recall $|\Sigma|=d$, then there are $(n+1)^d$ possible indices
\[
I\in\{0,1,\ldots,n\}^{\Sigma},
\]
and hence $(n+1)^d$ global periods $P^{(I)}(\Pi)$. On the other hand, the conjectural factorization involves only $d(n+1)$ basic periods
\[
P^{(s)}(\Pi,\imath),\qquad \imath\in\Sigma,\quad 0\leq s\leq n.
\]
Thus the collection of global periods contains far less information than the number of possible indices might suggest. The factorization conjecture can therefore be viewed as a statement that the dependence of $P^{(I)}(\Pi)$ on the different components $I(\imath)$ of $I$ is highly constrained. Our proof proceeds by first establishing the corresponding relations among the global periods, and then recovering the factorization from these relations.

\subsection{Basic lemmas}

For fixed $\Pi$ as in Conjecture \ref{factorization conjecture}, we view the global arithmetic periods as a function 

\begin{equation}
P^{(\cdot)}( \Pi): \{0,1,\cdots,n\}^{\Sigma} \rightarrow (E(\Pi)\otimes \C)^{\times}.
\end{equation}

Similarly, we can view the expected local arithmetic periods as functions:
\begin{equation}
P^{(\cdot)}( \Pi,\imath): \{0,1,\cdots, n\}\rightarrow (E(\Pi)\otimes \C)^{\times}
\end{equation}
for each $\imath\in \Sigma$.

Conjecture \ref{factorization conjecture} says nothing but the multiple variable function $P^{(\cdot)}({}^\sigma \Pi)$ can be factorized as products of single variable functions.\\

 In general, let $X$, $Y$ be two non-empty sets and $Z$ be a multiplicative abelian group.  
\begin{lem}
 Let $f$ be a map from $X\times Y$ to $Z$. The following two statements are equivalent:
 \begin{enumerate}
 \item There exist two maps $g:X\rightarrow Z$ and $h:Y\rightarrow Z$ such that $f(x,y)=g(x)h(y)$ for all $(x,y)\in X\times Y$.
 \item For all $x,x'\in X$ and $y,y'\in Y$, we have $f(x,y)f(x',y')=f(x,y')f(x',y)$.
 \end{enumerate} 
 Moreover, if the above equivalent statements are satisfied, the maps $g$ and $h$ are unique up to scalars.
 
 \end{lem}
 
 \begin{dem}
 The direction that $1$ implies $2$ is trivial. Let us prove the inverse. 
 We fix any $y_{0}\in Y$ and define $g(x):=f(x,y_{0})$ for all $x\in X$. We then fix any $x_{0}\in X$ and define $h(y):=\cfrac{f(x_{0},y)}{g(x_{0})}=\cfrac{f(x_{0},y)}{f(x_{0},y_{0})}$. 
 
For any $x\in X$ and $y\in Y$, Statement $2$ tells us that $f(x,y)f(x_{0},y_{0})=f(x,y_{0})f(x_{0},y)$. Therefore $f(x,y)=f(x,y_{0})\times\cfrac{f(x_{0},y)}{f(x_{0},y_{0})}=g(x)h(y)$ as expected.

  \end{dem}

 Let $N$ be a positive integer and $X_{1},\cdots,X_{N}$ be some non-empty sets. Let $f$ be a map from $X_{1}\times X_{2}\times \cdots\times X_{N}$ to $Z$.
 
 The following corollary can be deduced from the above Lemma by induction on $N$.
 
  \begin{cor}\label{factorization lemma}
 
The following two statements are equivalent:
 \begin{enumerate}
 \item There exist maps $f_{k}:X_{k}\rightarrow Z$ for $1\leq k\leq N$ such that $f(x_{1},x_{2},\cdots,x_{N})=\prod\limits_{1\leq k\leq N} f_{k}(x_{k})$ for all $x_{k}\in X_{k}$, $1\leq k\leq N$.
 \item Given any $x_{j},x'_{j}\in X_{j}$ for each $1\leq j\leq N$, we have 
\begin{eqnarray}
&f(x_{1},x_{2},\cdots,x_{N})\times f(x'_{1},x'_{2},\cdots,x'_{N})&\nonumber\\
&=f(x_{1},\cdots,x_{k-1},x'_{k},x_{k+1},\cdots,x_{N})\times f(x'_{1},\cdots x'_{k-1},x_{k},x'_{k+1},\cdots,x'_{N})&\nonumber
\end{eqnarray} for any $1\leq k\leq N$.
 \end{enumerate} 
 Moreover, if the above equivalent statements are satisfied then for any $\lambda_{1},\cdots,\lambda_{N}\in Z$ such that $\lambda_{1}\cdots\lambda_{N}=1$, we have another factorization $f(x_{1},\cdots,x_{N})=\prod\limits_{1\leq i\leq N}(\lambda_{i}f_{i})(x_{i})$. Each factorization of $f$ is of the above form.

We fix $a_{i}\in X_{i}$ for each i and $c_{1},\cdots,c_{N}\in Z$ such that $f(a_{1},\cdots,a_{N})=c_{1}\cdots c_{N}$. If the above equivalent statements are satisfied then there exists a unique factorization such that $f_{i}(a_{i})=c_{i}$.

  \end{cor}

\begin{rem}  \label{remark factorization}
If $\#X_{k}\geq 3$ for all $k$, it is enough to verify the condition in statement $2$ of the above corollary in the case $x_{j}\neq x'_{j}$ for all $1\leq j\leq N$.

In fact, when $\#X_{k}\geq 3$ for all $k$, for any $1\leq j\leq N$ and any $y_{j},y'_{j}\in X_{j}$, we may take $x_{j} \in X_{j}$ such that $x_{j}\neq y_{j}$, $x_{j}\neq y_{j}'$.

We fix any $1\leq k\leq N$. If statement $2$ is verified when $x_{j}\neq x'_{j}$ for all $j$ then for any $y_{k}\neq y'_{k}$, we have
\begin{eqnarray}
&&f(y_{1},y_{2},\cdots,y_{N})f(y'_{1},y'_{2},\cdots,y'_{N}) f(x_{1},x_{2},\cdots,x_{N}) \nonumber\\
&=&f(y_{1},y_{2},\cdots,y_{N})f(y'_{1},\cdots y'_{k-1},x_{k},y'_{k+1},\cdots,y'_{N})\times\nonumber\\
&& \hspace{20pt} f(x_{1},\cdots,x_{k-1},y'_{k},x_{k+1},\cdots x_{N}) \nonumber\\
 &=&f(y_{1},y_{2},\cdots,y_{N})f(x_{1},\cdots,x_{k-1},y'_{k},x_{k+1},\cdots x_{N})\times\nonumber\\
&&  \hspace{20pt} f(y'_{1},\cdots y'_{k-1},x_{k},y'_{k+1},\cdots,y'_{N})
 \nonumber\\
 &=& f(y_{1},\cdots,y_{k-1},y'_{k},y_{k+1},\cdots,y_{N})f(x_{1},\cdots,x_{k-1},y_{k},x_{k+1},\cdots,x_{N})\times \nonumber\\
 && \hspace{20pt} f(y'_{1},\cdots y'_{k-1},x_{k},y'_{k+1},\cdots,y'_{N})\nonumber\\
 &=& f(y_{1},\cdots,y_{k-1},y'_{k},y_{k+1},\cdots,y_{N})f(y'_{1},\cdots y'_{k-1},y_{k},y'_{k+1},\cdots,y'_{N})f(x_{1},x_{2},\cdots,x_{N}).\nonumber
\end{eqnarray}
We have assumed $y_{k}\neq y'_{k}$ to guarantee that each time we apply the formula in Statement $2$, the coefficients satisfy $x_{j}\neq x'_{j}$ for all $1\leq j\leq N$.

Therefore \begin{eqnarray}
&f(y_{1},y_{2},\cdots,y_{N})\times f(y'_{1},y'_{2},\cdots,y'_{N})& \nonumber\\
&=f(y_{1},\cdots,y_{k-1},y'_{k},y_{k+1},\cdots,y_{N})\times f(y'_{1},\cdots y'_{k-1},y_{k},y'_{k+1},\cdots,y'_{N})&\nonumber
\end{eqnarray} if $y_{k}\neq y'_{k}$. If $y_{k}=y'_{k}$, this formula is trivially true. \\

We conclude that we can weaken the condition in Statement $2$ of the above Corollary to $x_{j}\neq x'_{j}$ for all $1\leq j\leq N$ when $\#X_{k}\geq 3$ for all $k$. We will verify this weaker condition in the application to the factorization of arithmetic automorphic periods.
\end{rem}

\subsection{A warm up: the restricted case}

  We consider the function $\prod\limits_{\imath \in\Sigma} \{0,1,\cdots,n\}\rightarrow \C^{\times}/E(\Pi)^{\times}$ which sends  $I=(I(\imath))_{\imath\in\Sigma}$ to $P^{(I)}(\Pi)$.
  
In this section we prove the $\operatorname{Aut}(\C/F^{\mathrm{Gal}})$-equivariant factorization for
$I\in\{1,\ldots,n-1\}^{\Sigma}$. We call this the \textit{restricted case}. The proof in this case is particularly short and elegant. Moreover, the restricted case will be used in the proof of the general case, so we first work on this case.\\

 \begin{thm}\label{restricted theorem}
  Let $\Pi$ be a cohomological conjugate self-dual cuspidal automorphic representation of $\operatorname{GL}_{n}(\Acm)$ for $n\geq 4$, which satisfies Hypothesis \ref{descent} if $n$ is even. \\
  
If $\Pi$ is $2$-regular, or if $\Pi$ satisfies Hypothesis \ref{nonvanishing1}, then there exist $\operatorname{Aut}(\C)$-families $(P^{(i)}({}^{\sigma} \Pi,\imath))_{\sigma\in Aut(\C)}$ of non-zero complex numbers for all $1\leq i\leq n-1$, $\imath\in\Sigma$ such that 
\begin{equation}
P^{(I)}(\Pi) \sim_{E(\Pi)} \prod\limits_{\imath\in\Sigma}P^{(I(\imath))}(\Pi,\imath)
\end{equation} for all $I=(I(\imath))_{\imath \in\Sigma}\in \{1,2,\cdots,n-1\}^{\Sigma}$.
Moreover, the relation is equivariant under the action of $\operatorname{Aut}(\C/F^{\mathrm{Gal}})$.
 \end{thm}

\begin{proof}

Let $I_{1}$ and $I_{2}$ be any two elements in $\{1,2,\cdots,n-1\}^{\Sigma}$ such that $I_{1,\imath}\neq I_{2,\imath}$ for any $\imath\in \Sigma$.

 Let $\imath_{0}$ be any element in $\Sigma$. We define $I'_{1}, I'_{2}\in \{1,2,\cdots,n-1\}^{\Sigma}$ by $I'_{1}(\imath):=I_{1}(\imath)$, $I'_{2}(\imath):=I_{2}(\imath)$ if $\imath \neq \imath_{0}$ and $I'_{1}(\imath_0):=I_{2}(\imath_0)$, $I'_{2}(\imath_0):=I_{1}(\imath_0)$.
 
  By Corollary \ref{factorization lemma} and Remark \ref{remark factorization}, note that $n\geq 4$, it is enough to show that 
  \begin{equation}\label{relation1}
  P^{(I_{1})}(\Pi)P^{(I_{2})}(\Pi)\sim_{E(\Pi)}P^{(I'_{1})}(\Pi)P^{(I'_{2})}(\Pi)
  \end{equation}
  and the relation is equivariant under the action of $\operatorname{Aut}(\C/F^{\mathrm{Gal}})$.\\

Since $I_{1}(\imath)\neq I_{2}(\imath)$  for all $\imath\in\Sigma$, we can always find $I_{3},\cdots,I_{n-1}\in \{1,2,\cdots,n-1\}^{\Sigma}$ such that for all $\imath\in\Sigma$, the $(n-1)$ numbers $I_{u}(\imath)$, $1\leq u\leq n-1$ run over $1,2,\cdots,n-1$. In other words, conditions in Theorem \ref{main step for factorization} are verified.
   
 By Theorem \ref{main step for factorization}, we have 
 \begin{equation}\nonumber p(\Pi)\sim_{E(\Pi)} p(\Pi_{\infty})P^{(I_{1})}(\Pi)P^{(I_{2})}(\Pi)\prod\limits_{3\leq u\leq n-1} P^{(I_{u})}(\Pi).
 \end{equation}
 
 We use the same $m$ in both applications of the theorem.
At $\imath_0$, the two weights assigned to $I_1(\imath_0)$ and
$I_2(\imath_0)$ are interchanged, and all other weights are unchanged.
Thus the two representations $\tau_\infty$ are isomorphic. Using the
same archimedean cohomology generators under this identification,
we obtain the same factor $p(\Pi_\infty)$ in both formulas.\\

 On the other hand, it is easy to see that $I'_{1}$, $I'_{2}$, $I_{3},\cdots,I_{n-1}$ also satisfy conditions in Theorem \ref{main step for factorization}. Therefore  \begin{equation}\nonumber
 p(\Pi)\sim_{E(\Pi)} p(\Pi_{\infty}) P^{(I'_{1})}(\Pi)P^{(I'_{2})}(\Pi)\prod\limits_{3\leq u\leq n-1} P^{(I_{u})}(\Pi).
\end{equation}

We conclude at last $P^{(I_{1})}(\Pi)P^{(I_{2})}(\Pi)\sim_{E(\Pi)}P^{(I'_{1})}(\Pi)P^{(I'_{2})}(\Pi)$ and then the above theorem follows.
 \end{proof}

\bigskip
  
  \subsection{Factorization of arithmetic automorphic periods: complete case}\label{complete case}

\text{}\\

\begin{thm}\label{complete theorem}
 Let $\Pi$ be a cohomological conjugate self-dual cuspidal automorphic representation of $\operatorname{GL}_{n}(\Acm)$, which satisfies Hypothesis \ref{descent} if $n$ is even. \\
 
If $\Pi$ is $5$-regular, or if $\Pi$ is $1$-regular and satisfies Hypothesis \ref{nonvanishing2}, then there exist $\operatorname{Aut}(\C)$-families $(P^{(i)}({}^{\sigma} \Pi,\imath))_{\sigma\in Aut(\C)}$  of non-zero complex numbers for all $0\leq i\leq n$, $\imath\in\Sigma$ such that 
\begin{equation}
P^{(I)}(\Pi) \sim_{E(\Pi)} \prod\limits_{\imath\in\Sigma}P^{(I(\imath))}(\Pi,\imath)
\end{equation} for all $I=(I(\imath))_{\imath \in\Sigma}\in \{0,1,2,\cdots,n\}^{\Sigma}$.
Moreover, the relation is equivariant under the action of $\operatorname{Aut}(\C/F^{\mathrm{Gal}})$.

\end{thm}

\begin{proof}

 If $n=1$, Conjecture \ref{factorization conjecture} is known as the multiplicativity of CM periods (see Proposition \ref{propCM}). We may assume that $n\geq 2$. The set $\{0,1,\cdots,n\}$ has at least $3$ elements, and then Remark \ref{remark factorization} can apply.\\
 
 Let $I_{1},I_{2}\in \{0,1,2,\cdots,n\}^{\Sigma}$. We assume that for all $\imath\in\Sigma$, $I_{1}(\imath)\neq I_{2}(\imath)$.
 
 Let $\imath_{0}$ be any element in $\Sigma$. We define $I'_{1}, I'_{2}\in \{0,1,2,\cdots,n\}^{\Sigma}$ as in the proof of Theorem \ref{restricted theorem}, i.e., $I'_{1}=I_{1}$ and $I'_{2}=I_{2}$ at places different from $\imath_{0}$, and $I'_{1}(\imath_{0})=I_{2}(\imath_{0})$, $I'_{2}(\imath_{0})=I_{1}(\imath_{0})$. \\
 
 It is enough to show that \begin{equation}\label{factorization equation}
 P^{(I_{1})}(\Pi)P^{(I_{2})}(\Pi)\sim_{E(\Pi)}P^{(I'_{1})}(\Pi)P^{(I'_{2})}(\Pi).
 \end{equation}\\
 
 We write the infinity type of $\Pi$ at $\imath\in \Sigma$ as $(z^{\alpha_{i}(\imath)}\bar{z}^{-\alpha_{i}(\imath)})$ with $\alpha_{1}(\imath)>\alpha_{2}(\imath)>\cdots >\alpha_{n}(\imath)$. \\

We assume that $n$ is odd first. Then all $\alpha_{i}(\imath)$ are integers.\\

For $u=1$ or $2$ and $\imath\in\Sigma$, let $k_{u}(\imath)$ be an integer such that $\alpha_{n-I_{u}(\imath)}(\imath)>-k_{u}(\imath)>\alpha_{n-I_{u}(\imath)+1}(\imath)$. Here we set $\alpha_{0}(\imath)=+\infty$ and $\alpha_{n+1}(\imath)=-\infty$ for any $\imath$.\\

Let $\chi_{u}$ be a conjugate self-dual algebraic Hecke character of $F$ with infinity type $z^{k_{u}(\imath)}\overline{z}^{-k_{u}(\imath)}$ at $\imath\in \Sigma$. By twisting of finite order characters, we may assume that $\chi_{u}$ satisfies the local condition in Theorem \ref{n*1}. Note that
$I(\Pi,\chi_{u})(\imath)=\#\{i\mid k_{u}(\imath)+\alpha_{i}(\imath)<0\}=I_{u}(\imath)$.\\

We remark that for any $\imath\in \Sigma$, the numbers  $-k_{1}(\imath)$, $-k_{2}(\imath)$, $\alpha_{1}(\imath), \alpha_{2}(\imath), \cdots, \alpha_{n}(\imath)$ are all different. Hence the triple $(\Pi, \chi_{1}^{c},\chi_{2}^{c})$ verifies Hypothesis \ref{hypothesisisobaric}. Let $\tau:=\tau(\Pi, \chi_{1}^{c}, \chi_{2}^{c})=\Pi\boxplus \chi_{1}^{c}\boxplus \chi_{2}^{c}$ be an Eisenstein representation. \\

 Let $\rho$ be a cuspidal conjugate self-dual cohomological representation of $\operatorname{GL}_{n+3}(\AF)$ as in section \ref{sectionaap} such that $(\rho,\tau)$ is balanced. For example, we can take $\rho$ to be the automorphic induction of a conjugate self-dual Hecke character on a larger CM field (cf. proof of Theorem $4.17$ of \cite{grobnerlin}).\\
 
 If $\Pi$ is moreover $5$-regular, then for any $\imath\in \Sigma$, we have $\alpha_{i}(\imath)-\alpha_{i+1}(\imath)\geq 6$ for any $i$ and we may take $-k_{u}(\imath)$ at least of distance $3$ from any of the $\alpha_{i}$'s. In particular, $\tau$ is $2$-regular. It is easy to see that we may take $\rho$ to be $2$-regular such that $3/2$ is critical for $\rho\times \tau$. When $n+3$ is even, we may realize the same infinity type by stable
base change from the quasi-split unitary group, prescribing a Steinberg
component at an inert finite place and a supercuspidal component at
a split finite place by Shin's automorphic Plancherel density theorem
(Theorem~5.7 of \cite{Shindensity}). The split component ensures cuspidality of the base
change, and the inert component gives Hypothesis~\ref{descent}.\\

With $\rho$ fixed, we may choose the finite-order twists of the $\chi_u$ so that the local
conditions in Theorem~\ref{n*1} hold both for $\chi_u$ on the $\Pi$ side and for $\chi_u^c$
on the $\rho$ side. Indeed, at a common non-split finite place we may twist by
conjugate self-dual finite order characters of sufficiently large conductor to avoid both
finite exceptional sets without changing the infinity types. We take $m=1$. By Lemma~\ref{criticalcondition} the point $3/2$ is critical,
and $L^S(3/2,\rho\times\tau)\ne0$ by absolute convergence.\\

Otherwise we choose $\chi_1,\chi_2$ and $\rho$ simultaneously for the fixed $\imath_0$
as in Hypothesis~\ref{nonvanishing2}, and take $m=0$. Hypothesis \ref{nonvanishing2} guarantees that $L^{S}(1/2+m,\rho\times\tau)\neq 0$.\\

We now apply Theorem \ref{Whittaker period theorem CM} to $(\rho,\tau)$ and get:
\begin{eqnarray}\label{final1}
L^{S}(\cfrac{1}{2}+m,\rho\times\tau)&=&L^{S}(\cfrac{1}{2}+m,\rho\times \Pi)L^{S}(\cfrac{1}{2}+m,\rho\times \chi_{1}^{c})L^{S}(\cfrac{1}{2}+m,\rho\times \chi_{2}^{c})\\
&\sim_{E(\rho)E(\tau)} &p(m,\rho_{\infty},\tau_{\infty})p(\rho)p(\tau).\nonumber
\end{eqnarray}

\medskip

For $u=1$ or $2$, by Theorem \ref{n*1} and the fact that $\chi_{u}$ is conjugate self-dual, we have
\begin{equation}\label{final3}
L^{S}(\cfrac{1}{2}+m,\rho\times \chi_{u}^{c}) 
\sim_{E(\rho)E(\tau)} (2\pi i)^{(\frac{1}{2}+m)d(n+3)} P^{(I(\rho,\chi_{u}^{c}))}(\rho)\prod\limits_{\imath\in\Sigma} p(\widecheck{\chi_{u}},\imath)^{-2I(\rho,\chi_{u}^{c})(\imath)+(n+3)}.
\end{equation}

\medskip

We now look at the right-hand side of \ref{final1}. Theorem \ref{isobaricWhittaker} implies that
\begin{equation}\label{final4}
p(\tau)\sim_{E(\tau)} p(\Pi)L^{S}(1,\Pi\otimes \chi_{1})L^{S}(1,\Pi\otimes \chi_{2})L^{S}(1,\chi_{1}\chi_{2}^{c})
\end{equation}

\bigskip

 By Theorem \ref{n*1} again, for $u=1,2$, we have \begin{equation}\label{final5}
L^{S}(1,\Pi\times \chi_{u}) \sim_{E(\tau)} (2\pi i)^{dn} P^{(I(\Pi,\chi_{u}))}(\Pi)\prod\limits_{\imath\in\Sigma} p(\widecheck{\chi_{u}},\imath)^{2I(\Pi,\chi_{u})(\imath)-n}.
\end{equation}

\medskip
 
 Moreover, $L^{S}(1,\chi_{1}\chi_{2}^{c})\sim_{E(\tau)} (2\pi i)^{d}\prod\limits_{\imath\in\Sigma}p(\widecheck{\chi_{1}},\imath)^{t(\imath)}p(\widecheck{\chi_{2}},\imath)^{-t(\imath)}$ where $t(\imath)=1$ if $k_{1}(\imath)<k_{2}(\imath)$, $t(\imath)=-1$ if $k_{1}(\imath)>k_{2}(\imath)$.\\
 
 We claim that:
 \begin{eqnarray}\label{final6}
-2I(\rho,\chi_{1}^{c})(\imath)+(n+3)=2I(\Pi,\chi_{1})(\imath)-n+t(\imath),\\\nonumber
-2I(\rho,\chi_{2}^{c})(\imath)+(n+3)=2I(\Pi,\chi_{2})(\imath)-n-t(\imath).
\end{eqnarray}
 We shall prove these in Lemma \ref{mainprooflemma} at the end. This implies that the CM periods on both sides of equation (\ref{final1}) cancel.\\

Compare equation (\ref{final1}) with equations (\ref{final3}), (\ref{final4}) and (\ref{final5}), we deduce that if $L^{S}(\cfrac{1}{2}+m,\rho\times\tau)\neq 0$, then, after cancelling the CM periods, the left-hand side of equation (\ref{final1}) remains 
 $$L^{S}(\cfrac{1}{2}+m,\rho\times \Pi) (2\pi i)^{(1+2m)d(n+3)}P^{(I(\rho,\chi_{1}^{c}))}(\rho)P^{(I(\rho,\chi_{2}^{c}))}(\rho),$$ and the right hand side of equation (\ref{final1})
 remains $$p(m,\rho_{\infty},\tau_{\infty})(2\pi i)^{d(2n+1)}p(\rho)p(\Pi)P^{(I_{1})}(\Pi)P^{(I_{2})}(\Pi).$$

\medskip
 
 We define $c(m,\rho_{\infty},\tau_{\infty}):=p(m,\rho_{\infty},\tau_{\infty})^{-1}(2\pi i)^{(1+2m)d(n+3)-d(2n+1)}$. We deduce that:
 \begin{equation}\label{finalmain}
 p(\rho)p(\Pi)P^{(I_{1})}(\Pi)P^{(I_{2})}(\Pi)\sim_{E(\rho)E(\tau)}c(m,\rho_{\infty},\tau_{\infty})L^{S}(\frac{1}{2}+m,\rho\times \Pi)P^{(I(\rho,\chi_{1}^{c}))}(\rho)P^{(I(\rho,\chi_{2}^{c}))}(\rho)
 \end{equation}

\medskip

Now let $\chi_{1}'$, $\chi_{2}'$ be two conjugate self-dual algebraic Hecke characters of $F$ such that $\chi'_{1,\imath}=\chi_{1,\imath}$ and $\chi'_{2,\imath}=\chi_{2,\imath}$ for $\imath\neq \imath_{0}$, $\chi'_{1,\imath_{0}}=\chi_{2,\imath_{0}}$ and $\chi'_{2,\imath_{0}}=\chi_{1,\imath_{0}}$ and $\chi_{1}'$, $\chi_{2}'$ verify the local conditions in Theorem \ref{n*1}.\\

When $m=0$, apply Hypothesis~\ref{nonvanishing1} to the same $\rho$, we may assume furthermore that
$L^{S}(1/2,\rho\times(\chi'_{u})^{c})\neq 0$ for $u=1,2$.
Since $L^{S}(1/2,\rho\times\Pi)\neq 0$ by the factorization of
$L^{S}(1/2,\rho\times\tau)$, we get
$L^{S}(1/2,\rho\times\tau')\neq 0$ as well.\\

Let $\tau':=\tau(\Pi,\chi'_{1}\text{}^{c},\chi'_{2}\text{}^{c})$. We have $\tau_{\infty}\cong \tau'_{\infty}$. In particular, pair $(\rho,\tau')$ is also balanced and $c(m,\rho_{\infty},\tau_{\infty})= c(m,\rho_{\infty},\tau'_{\infty})$. When $m=1$, the point $3/2$ is also critical for $\rho\times\tau'$
since $\tau'_\infty\cong\tau_\infty$, and the $L$-value is non-zero
by absolute convergence. Thus \eqref{finalmain} holds with
$\chi_u$ replaced by $\chi'_u$ and with the same $m$. In particular, we get

\begin{equation}\label{last compare factorization}
\cfrac{P^{(I(\rho,\chi'_{1}\text{}^{c}))}(\rho)P^{(I(\rho,\chi'_{2}\text{}^{c}))}(\rho)}{P^{(I(\rho,\chi_{1}^{c}))}(\rho)P^{(I(\rho,\chi_{2}^{c}))}(\rho)} \sim_{E(\rho)E(\tau)E(\tau')}
\cfrac{P^{(I'_{1})}(\Pi)P^{(I'_{2})}(\Pi)}{P^{(I_{1})}(\Pi)P^{(I_{2})}(\Pi)}.
\end{equation}

\medskip

Hence to prove (\ref{factorization equation}), it is enough to show the left-hand side of the above equation is a number in $E(\rho)^{\times}$. We notice that the left-hand side is the situation of the restricted case, i.e., Theorem \ref{restricted theorem}.\\

In fact, $I(\rho,\chi'_{1}\text{}^{c})(\imath)=I(\rho,\chi_{1}\text{}^{c})(\imath)$, $I(\rho,\chi'_{2}\text{}^{c})(\imath)=I(\rho,\chi_{2}\text{}^{c})(\imath)$ for $\imath\neq \imath_{0}$ and $I(\rho,\chi'_{1}\text{}^{c})(\imath_{0})=I(\rho,\chi_{2}\text{}^{c})(\imath_{0})$, $I(\rho,\chi'_{2}\text{}^{c})(\imath_{0})=I(\rho,\chi_{1}\text{}^{c})(\imath_{0})$. Moreover, these numbers are all in $\{1,2,\cdots,(n+3)-1\}$. Theorem \ref{restricted theorem} then implies that the left-hand side is in $E(\rho)^{\times}$. Here if $\Pi$ is $5$-regular, then $\rho$ is $2$-regular, and Theorem \ref{restricted theorem} holds. Otherwise, we assume that $\rho$ satisfies the non-vanishing hypothesis \ref{nonvanishing1}. It is included in the Hypothesis \ref{nonvanishing2}.  \\

In other words, we have 
$$
1\sim_{E(\rho)E(\tau)E(\tau')}
\cfrac{P^{(I'_{1})}(\Pi)P^{(I'_{2})}(\Pi)}{P^{(I_{1})}(\Pi)P^{(I_{2})}(\Pi)}
$$ and we can finally reduce $E(\rho)E(\tau)E(\tau')$ to $E(\Pi)$ by the Minimizing Lemma. All the equations above are equivariant under the action of $\operatorname{Aut}(\C/F^{\mathrm{Gal}})$.\\

When $n$ is even, all $\alpha_{i}(\imath)$ are in $\Z+1/2$. We consider $\tau$ the Langlands sum of $\Pi$, $\chi_{1}^{c}\eta$ and $\chi_{2}^{c}\eta$ where $\chi_{1}$, $\chi_{2}$ are two suitable algebraic Hecke characters of $F$. The proof in the odd case works step by step. We sketch the main steps here. \\

For $u=1$ or $2$ and $\imath\in\Sigma$, let $k_{u}(\imath)$ be an integer such that $\alpha_{n-I_{u}(\imath)}(\imath)>-k_{u}(\imath)+1/2>\alpha_{n-I_{u}(\imath)+1}(\imath)$.\\

 Let $\chi_1,\chi_2$ be conjugate self-dual algebraic Hecke characters with the prescribed
infinity types and let $\tau:=\tau(\Pi,\chi_1^c,\chi_2^c)=\Pi\boxplus\chi_1^c\eta\boxplus\chi_2^c\eta$.
As in the odd case, we take $\rho$ to be a cuspidal conjugate self-dual cohomological
representation of $\operatorname{GL}_{n+3}(\AF)$.
If $\Pi$ is $5$-regular, choose $-k_u(\imath)+1/2$ at distance at least $3$ from each
$\alpha_i(\imath)$ and choose the weights of $\rho$ from the weights of $\tau$ as above.
Then $(\rho,\tau)$ is balanced, $\rho$ is $2$-regular, and we take $m=1$. For both the original and the
interchanged infinity types, we choose the finite-order twists so that $\chi_u\psi^c$ satisfies the local
conditions for $\Pi$ and $\chi_u^c\psi$ satisfies them for $\rho$.
Otherwise we take $m=0$ and choose all the characters and the same $\rho$ as in Hypothesis~\ref{nonvanishing2}.
In both cases $1/2+m$ is critical and $L^S(1/2+m,\rho\times\tau)\ne0$.\\
 
 We apply Theorem \ref{Whittaker period theorem CM} to $(\rho,\tau)$ and get:
\begin{eqnarray}\label{finaleven1}
L^{S}(\cfrac{1}{2}+m,\rho\times\tau)&=&L^{S}(\cfrac{1}{2}+m,\rho\times \Pi)L^{S}(\cfrac{1}{2}+m,\rho\times \chi_{1}^{c}\eta)L^{S}(\cfrac{1}{2}+m,\rho\times \chi_{2}^{c}\eta)\\
&\sim_{E(\rho)E(\tau)} &p(m,\rho_{\infty},\tau_{\infty})p(\rho)p(\tau).\nonumber
\end{eqnarray}

\medskip

Recall $\psi:=\eta\|\cdot\|^{1/2}$. For $u=1$ or $2$, by Theorem \ref{n*1} and the fact that $\chi_{u}$ is conjugate self-dual, we have
\begin{eqnarray}\label{finaleven3}
&&L^S(\tfrac12+m,\rho\times\chi_u^c\eta)
 = L^S(m,\rho\times\chi_u^c\psi) \\
 &\sim_{E(\rho)E(\tau)}& (2\pi i)^{md(n+3)}
       P^{(I(\rho,\chi_u^c\psi))}(\rho) \prod\limits_{\imath\in \Sigma}\left[p(\widecheck{\chi_u},\imath)^{n+3-2I(\rho,\chi_u^c\psi)(\imath)}p(\widecheck{\psi},\imath)^{I(\rho,\chi_u^c\psi)(\imath)}
       p(\widecheck{\psi},\bar\imath)^{n+3-I(\rho,\chi_u^c\psi)(\imath)} \right]\nonumber
       \end{eqnarray}
\medskip

We now look at the right-hand side of \ref{finaleven1}. Theorem \ref{isobaricWhittaker} implies that
\begin{equation}\label{finaleven4}
p(\tau)\sim_{E(\tau)} p(\Pi)L^{S}(1,\Pi\otimes \chi_{1}\eta^{c})L^{S}(1,\Pi\otimes \chi_{2}\eta^{c})L^{S}(1,\chi_{1}\chi_{2}^{c})
\end{equation}

\medskip
 
 By Theorem \ref{n*1} again, for $u=1,2$, we have 
  \begin{eqnarray}\label{finaleven5}
\begin{aligned}
 &&L^S(1,\Pi\times\chi_u\eta^c)
 = L^S(1/2,\Pi\times\chi_u\psi^c)\\
 &\sim_{E(\tau)}& (2\pi i)^{dn/2}P^{(I_u)}(\Pi)
       \prod_{\imath\in\Sigma} \left[ p(\widecheck{\chi_u},\imath)^{2I(\Pi,\chi_u\psi^c)(\imath)-n}       p(\widecheck{\psi},\imath)^{n-I(\Pi,\chi_u\psi^c)(\imath)}
       p(\widecheck{\psi},\bar\imath)^{I(\Pi,\chi_u\psi^c)(\imath)} \right].
\end{aligned}
\end{eqnarray}

Same as the odd case, the CM periods of $\chi_{1}$ and $\chi_{2}$ cancel on both sides. It remains to compare the CM periods of $\psi$.

On the left hand side of equation (\ref{finaleven1}), the term involving CM periods of $\psi$ equals
$$\mathcal{L}(\psi):=\prod\limits_{\imath\in \Sigma}\left[ p(\widecheck{\psi},\imath)^{I(\rho,\chi_{1}^{c}\psi)(\imath)+I(\rho,\chi_{2}^{c}\psi)(\imath)}p(\widecheck{\psi},\bar\imath)^{2n+6-I(\rho,\chi_{1}^{c}\psi)(\imath)-I(\rho,\chi_{2}^{c}\psi)(\imath)}.\right]$$

 The term concerns CM periods of $\psi$ on the right hand side of (\ref{finaleven1}) equals 
$$\mathcal{R}(\psi):=\prod\limits_{\imath\in \Sigma}\left[ p(\widecheck{\psi},\imath)^{2n-I(\Pi,\chi_{1}\psi^c)(\imath)-I(\Pi,\chi_{2}\psi^c)(\imath)}p(\widecheck{\psi},\bar\imath)^{I(\Pi,\chi_{1}\psi^c)(\imath)+I(\Pi,\chi_{2}\psi^c)(\imath)}\right].$$

The proof of Lemma~\ref{mainprooflemma} applies with $k_u(\imath)-1/2$ in place of
$k_u(\imath)$. The two indices are now $I(\rho,\chi_u^c\psi)$ and $I(\Pi,\chi_u\psi^c)$.\\

Then for each $\imath\in \Sigma$, we have
$$-I(\rho,\chi_{1}^{c}\psi)(\imath)-I(\rho,\chi_{2}^{c}\psi)(\imath)+(n+3)=I(\Pi,\chi_{1}\psi^{c})(\imath)+I(\Pi,\chi_{2}\psi^{c})(\imath)-n.$$

Hence 
$$\mathcal{L}(\psi)/\mathcal{R}(\psi)=\prod\limits_{\imath\in \Sigma}\left[ p(\widecheck{\psi},\imath)^{3}p(\widecheck{\psi},\bar\imath)^{3}\right]\sim_{E(\psi)}\prod\limits_{\imath\in \Sigma}p(\widecheck{\psi\psi^{c}},\imath)^{3}\sim_{E(\psi)}\prod\limits_{\imath\in \Sigma}p(||\cdot ||^{-1},\imath)^{3}\sim_{E(\psi)}(2\pi i)^{3d}$$

The remaining part is the same as the odd case.

\end{proof}

\bigskip

 \begin{hyp}\label{nonvanishing2}
 Let $\Pi$ be a cohomological conjugate self-dual cuspidal automorphic representation of $\operatorname{GL}_{n}(\Acm)$, which satisfies Hypothesis \ref{descent} if $n$ is even. \\
 
  We denote the infinity type of $\Pi$ at $\imath\in \Sigma$ by $(z^{\alpha_{i}(\imath)}\overline{z}^{-\alpha_{i}(\imath)})_{1\leq i\leq n}$ with $\alpha_{i}(\imath)\in \Z+\tfrac{n-1}{2}$, $1\leq i\leq n$ and in decreasing order.\\
  
  Let $e=0$ if $n$ is odd and $e=1$ if $n$ is even. Let $\{k_{u}(\imath)\}_{1\leq u\leq 2, \imath\in \Sigma}$ be a family of integers such that $-k_{1}(\imath)+e/2$, $-k_{2}(\imath)+e/2$, $\alpha_{1}(\imath), \alpha_{2}(\imath),\cdots, \alpha_{n}(\imath)$ are different for any $\imath\in \Sigma$.\\

  Then there exist algebraic conjugate self-dual Hecke characters
$\chi_{1}$ and $\chi_{2}$, with $\chi_{u}$ of infinity type
$z^{k_{u}(\imath)}\overline{z}^{-k_{u}(\imath)}$ at each
$\imath\in\Sigma$ for $u=1,2$, and a cohomological conjugate
self-dual cuspidal automorphic representation $\rho$ of
$\operatorname{GL}_{n+3}(\Acm)$ such that
\begin{enumerate}
\item the pair $(\rho,\tau)$ is balanced and
$L^{S}(1/2,\rho\times\tau)\neq 0$, where
$\tau=\Pi\boxplus\chi_{1}^{c}\eta^{e}\boxplus\chi_{2}^{c}\eta^{e}$;
\item for $u=1,2$, the character $\chi_u(\psi^c)^e$ satisfies
the local conditions in Theorem~\ref{n*1} for $\Pi$, and
$\chi_u^c\psi^e$ satisfies them for $\rho$;
\item $\rho$ satisfies Hypothesis~\ref{nonvanishing1} and,
if $n+3$ is even, Hypothesis~\ref{descent}.
\end{enumerate}

\end{hyp}

In practice, we can take $L$ to be a cyclic extension of $\cm$ of degree $n+3$ and $\rho$ to be constructed from the automorphic induction of an algebraic conjugate self-dual Hecke character of $L$ (twisted by $\eta$ when $n+3$ is even) (cf. Definition $3.5$ of \cite{grobnerlin}). The above hypothesis then becomes the non-vanishing of central values of $L$-functions of Hecke characters and of $L$-functions of $\Pi$ twisted by Hecke characters.

\bigskip

We finally prove the technical lemma used in the above proof:
\begin{lem}\label{mainprooflemma}
We keep the notation in the above proof. For all $\imath\in\Sigma$, \begin{eqnarray}\nonumber
-2I(\rho,\chi_{1}^{c})(\imath)+(n+3)=2I(\Pi,\chi_{1})(\imath)-n+t(\imath),\\\nonumber
-2I(\rho,\chi_{2}^{c})(\imath)+(n+3)=2I(\Pi,\chi_{2})(\imath)-n-t(\imath).
\end{eqnarray}
\end{lem}
 \begin{proof}
 We write the infinity type of $\Pi$ at $v\in S_{\infty}$ by $(z^{a_{i}(\imath)}\overline{z}^{-a_{i}(\imath)})_{1\leq i\leq n}$ with $a_{1}(\imath)>a_{2}(\imath)>\cdots >a_{n}(\imath)$.
 
Similarly, write the infinity type of $\tau$ at $v\in S_{\infty}$ by $(z^{b_{i}(\imath)}\overline{z}^{-b_{i}(\imath)})_{1\leq i\leq n+2}$ with $b_{1}(\imath)>b_{2}(\imath)>\cdots >b_{n+2}(\imath)$. The set $\{b_{i}(\imath),1\leq i\leq n+2\}=\{a_{i}(\imath),1\leq i\leq n\}\cup \{-k_{1}(\imath),-k_{2}(\imath)\}$.
 
Write $(z^{c_{i}(\imath)}\overline{z}^{-c_{i}(\imath)})_{1\leq i\leq n+3}$ for the infinity type of $\rho$ at $v\in S_{\infty}$. Since $(\rho,\tau)$ is balanced, we have for all $\imath\in\Sigma$,
$$-c_{n+3}(\imath)>b_{1}(\imath)>-c_{n+2}(\imath)>b_{2}(\imath)>\cdots >-c_{2}(\imath)>b_{n+2}(\imath)>-c_{1}(\imath).$$

 By definition, we have 
 \begin{equation}\nonumber I(\rho,\chi_{1}^{c})(\imath)=\#\{1\leq i\leq n+3\mid -c_{i}(\imath)>-k_{1}(\imath)\}.
 \end{equation}

Therefore \begin{eqnarray}\nonumber
I(\rho,\chi_{1}^{c})(\imath)&=&\#\{1\leq i\leq n+2\mid b_{i}(\imath)>-k_{1}(\imath)\}+1\\ \nonumber &=&
\#\{1\leq i\leq n\mid a_{i}(\imath)>-k_{1}(\imath)\}+\mathds{1}_{-k_{2}(\imath)>-k_{1}(\imath)}+1.
\end{eqnarray}

By definition, we have
\begin{equation}\nonumber
I(\Pi,\chi_{1})(\imath)=\#\{1\leq i\leq n\mid -a_{i}(\imath)>k_{1}(\imath)\}=n-\#\{1\leq i\leq n\mid a_{i}(\imath)>-k_{1}(\imath)\}.
\end{equation}

Therefore, $I(\rho,\chi_{1}^{c})(\imath)=n-I(\Pi,\chi_{1})(\imath)+\mathds{1}_{-k_{2}(\imath)>-k_{1}(\imath)}+1$. Hence we have
$-2I(\rho,\chi_{1}^{c})(\imath)+(n+3)=2I(\Pi,\chi_{1})(\imath)-n+1-2\mathds{1}_{-k_{2}(\imath)>-k_{1}(\imath)}$.

It is easy to verify that $1-2\mathds{1}_{-k_{2}(\imath)>-k_{1}(\imath)}=t(\imath)$. The first statement follows, and the second is similar to the first.

 \end{proof}

 \section{A motivic explanation}\label{motivic}

The conjecture has a natural interpretation from the motivic point of view. Roughly speaking, given a cohomological automorphic representation, we expect to attach a motive whose $L$-function agrees with its standard $L$-function. Let $\Pi$ be a cohomological, conjugate self-dual, cuspidal automorphic representation of $\operatorname{GL}_n(\Acm)$, satisfying Hypothesis \ref{descent} when $n$ is even. In \cite{GHL25}, we construct a motive $M=M(\Pi)$ over $F$ with coefficients in $E:=E(\Pi)$.

In general, let $M$ be a regular motive over $F$ with coefficients in a number field $E$ and pure of weight $w$. We have the following:

\begin{itemize}

\item Its \textbf{de Rham} realization $M_{\mathrm{DR}}$ is a free $F\otimes_{\Q}E$-module of rank $n$, endowed with a decreasing Hodge filtration
$$
M_{\mathrm{DR}}\supset\cdots\supset
F^{i}(M)\supset F^{i+1}(M)\supset\cdots,
$$
where each $F^{i}(M)$ is an $F\otimes_{\Q}E$-submodule of $M_{\mathrm{DR}}$. Notice that $F^{i}(M)$ need not be free as an $F\otimes_{\Q}E$-module, since its ranks may vary among the embeddings of $F$.\\

\item For every $\imath\in J_{F}$, the \textbf{Betti realization} $M_{\imath}$ is an $n$-dimensional $E$-vector space. It is endowed with a Hodge decomposition
$$
M_{\imath}\otimes_{\Q}\C=
\bigoplus_{p,q\in\Z,p+q=w}M_{\imath}^{p,q}
$$
as an $E\otimes_{\Q}\C$-module.\\

\item For each $\lambda$, a finite place of $E$, the \textbf{$\lambda$-adic realization} of $M$ is an $E_{\lambda}$-vector space endowed with an action of $Gal(\overline{F}/F)$ where $\overline{F}$ is an algebraic closure of $F$. The family $(M_{\lambda})_{\lambda}$ forms a compatible system of $\lambda$-adic representations. In particular, the $L$-function of $M$ can be defined as usual on a right half plane. It is conjectured that this $L$-function has meromorphic continuation and a functional equation. We remark that the $L$-values depend on the choice of embedding of $E\hookrightarrow \C$, and for any fixed $m$ such that the $L$-function has no pole for any embedding, we consider $L(m, M)$ as an element in $E\otimes \C$.

\item The \textbf{infinite Frobenius} at $\imath\in J_{F}$ is an $E$-linear isomorphism $F_{\infty,\imath}: M_{\imath} \rightarrow M_{\overline{\imath}}$, which satisfies $F_{\infty,\overline{\imath}}\circ F_{\infty,\imath}=Id$. We may extend it to an $E\otimes \C$-linear isomorphism $M_{\imath} \otimes \C \rightarrow M_{\overline{\imath}}\otimes \C$. It sends $M_{\imath}^{p,q}$ to $M_{\overline{\imath}}^{q,p}$. \\

\end{itemize}

The de Rham and Betti realizations are related by the comparison isomorphisms. More precisely, for every $\imath\in J_{F}$, there is an isomorphism of free $E\otimes_{\Q}\C$-modules
$$
I_{\infty,\imath}\colon
M_{\imath}\otimes_{\Q}\C
\xrightarrow{\ \sim\ }
M_{\mathrm{DR}}\otimes_{F,\imath}\C.
$$
It is compatible with the Hodge filtration in the sense that
\begin{equation}\label{equation Hodge 1}
I_{\infty,\imath}
\left(
\bigoplus_{\substack{p,q\in\Z\\ p\geq i}}
M_{\imath}^{p,q}
\right)\xrightarrow{\sim} 
F^{i}(M)\otimes_{F,\imath}\C.
\end{equation}

Let
$$
\mathbb M:=\operatorname{Res}_{F/\Q}M.
$$
Then $\mathbb M$ is a motive over $\Q$, with coefficients in $E$, of rank $2dn$. Its de Rham realization is $M_{DR}$, regarded as an $E$-vector space, whereas its Betti realization is $\bigoplus_{\imath\in J_{F}}M_{\imath}$.

Under the natural decomposition
$$
M_{\mathrm{DR}}\otimes_{\Q}\C\cong
\bigoplus_{\imath\in J_{F}}
M_{\mathrm{DR}}\otimes_{F,\imath}\C,
$$

the comparison isomorphism
$$
I_\infty:
\mathbb M_B\otimes_{\Q}\C
\xrightarrow{\ \sim\ }
\mathbb{M}_{\mathrm{DR}}\otimes_{\Q}\C
$$
is the direct sum of the local comparison isomorphisms
\begin{equation}\label{Ifactorize}
I_\infty=
\bigoplus_{\imath\in J_F}
I_{\infty,\imath}
\end{equation}

Its matrix coefficients are periods of $M$ with respect to the chosen rational bases. The $E$-algebra generated by these coefficients, together with the inverse of the determinant when necessary, is contained in the period algebra associated with $M$.

For example, we fix any $E$-bases of $\mathbb{M}_{B}$ and $\mathbb{M}_{DR}$ and extend them as $E\otimes \C$-bases of $\mathbb{M}_{B}\otimes_{\Q}\C$ and $\mathbb{M}_{DR}\otimes_{\Q}\C$ respectively, and define the period:
$$\delta(\mathbb{M}):=\det(I_\infty)\in (E\otimes \C)^{\times}$$
with respect to these bases. This period invariant is well-defined up to $E^\times$-multiplications.

Locally, for each $\imath\in J_{F}$, we fix any $E$-base of $M_{\imath}$ and extend it to an $E\otimes \C$-base of $M_{\imath}\otimes_{\Q}\C$, we fix any $E\otimes F$-base of $M_{DR}$ and extend it to an $E\otimes \C$-base of $M_{DR}\otimes_{F,\imath}\C$, we may define:
$$\delta(M,\imath):=\det(I_{\infty,\imath})\in (E\otimes \C)^{\times}$$
with respect to these bases. 

The decomposition $
I_\infty=
\bigoplus_{\imath\in J_F}
I_{\infty,\imath}
$ then implies that:
 $\delta(\mathbb{M})\sim_{E\otimes F^{\mathrm{Gal}}}\prod\limits_{\imath\in J_{F}}\delta(M,\imath)$.

The same principle applies to the appropriate determinants or minors defined using the Hodge filtration. From this point of view, the factorization of a global motivic period into local periods is a formal consequence of the decomposition of the comparison isomorphism over the embeddings of $F$.\\

We remark that as we allow the bases to vary independently, the resulting local factorization is naturally well-defined only up to multiplication by elements of $E\otimes F^{\mathrm{Gal}}$, or equivalently, we only obtain relations under the action of $\operatorname{Aut}(\C/F^{\mathrm{Gal}})$. To obtain relations under $\operatorname{Aut}(\C)$, one must first fix compatible rational bases globally. Then the action of $\operatorname{Aut}(\C)$ may permute the ordered local bases, thereby introducing additional signs in the determinant factorization. We refer, for example, to \cite{harrislin} Proposition 2.11 and Remark 2.3 for more discussion.\\

Two of the most famous periods for $\mathbb{M}$ are Deligne's periods $c^{\pm}(\mathbb{M})\in (E\otimes \C)^{\times}$, defined if $F_{\infty}$ acts on $\mathbb{M}^{w/2,w/2}$ as a scalar. Here we assume that $\mathbb{M}^{w/2,w/2}=0$ for simplicity. In fact, if $\mathbb{M}^{w/2,w/2}\neq0$, then there is no critical point for $\mathbb{M}$.\\

We then define $\mathbb{M}^{\pm}:=\mathbb{M}_{B}^{\pm F_{\infty}}$ and $F^{\pm}(\mathbb{M}):=F^{[(w+1)/2]}(\mathbb{M})$.\\

The composition
$$I_{\infty}^{\pm}:
\mathbb{M}^{\pm}\otimes_{\Q}\C\hookrightarrow \mathbb{M}_{B}\otimes_{\Q}\C\xrightarrow{I_{\infty}} \mathbb{M}_{\mathrm{DR}}\otimes_{\Q}\C \rightarrow \left(\mathbb{M}_{\mathrm{DR}}/F^{\pm}(\mathbb{M})\right)\otimes_{\Q}\C
$$
is then an isomorphism.\\

Deligne's periods:
$$c^{\pm}(\mathbb{M}):=\det(I_{\infty}^{\pm})\in (E\otimes \C)^{\times}$$
by fixing any $E$-bases of $\mathbb{M}^{\pm}$ and $\mathbb{M}_{\mathrm{DR}}/F^{\pm}(\mathbb{M})$ and extend to $E\otimes \C$-bases of both sides.\\

Deligne conjectured that:
\begin{conj}
If $m$ is critical for $\mathbb{M}$, i.e., the infinite $L$-factors on both sides of the functional equation are holomorphic, then we have:
$$L(m,\mathbb{M})\sim_{E} (2\pi i)^{d^{(-1)^{m}}m}c^{(-1)^{m}}(\mathbb{M})$$
where $d^{\pm}=dim(\mathbb{M})_{B}^{\pm F_{\infty}}$.
\end{conj}

For $\imath\in \Sigma$, we may define a local analogue $c^{\pm}(M,\imath)\in (E\otimes \C)^{\times}$ of $c^{\pm}(\mathbb{M})$ by restricing to  $I_{\infty,\imath}\bigoplus I_{\infty,\overline\imath}$, see section $2.3$ of \cite{harrislin}. We remark here that we need to consider the action of $F_{\infty}$ and hence we need to consider the pair $(\imath,\overline\imath)$ together. The decomposition of $I_{\infty}=\bigoplus_{\imath\in \Sigma}\left( I_{\infty,\imath}\bigoplus I_{\infty,\overline\imath}\right)$ implies a natural decomposition (cf. Proposition 2.11 of \cite{harrislin})
$$c^{\pm}(Res_{F/\Q}M)\sim_{E\otimes F^{\mathrm{Gal}}} \prod\limits_{\imath\in \Sigma} c^{\pm}(M,\imath).$$

We first fix an embedding of $E\hookrightarrow \C$, Let $\imath\in J_{F}$ and $1\leq i\leq n$. Let $(p_{i}(\imath),q_{i}(\imath)=w-p_{i}(\imath))_{1\leq i\leq n}$ with $p_1(\imath)>p_{2}(\imath)>\cdots >p_{n}(\imath)$ be the Hodge type of $M$ at $\imath$. In particular, we have $p_{i}(\imath)=q_{n+1-i}(\overline\imath)$.\\

For each $\imath\in J_{F}$, let $0\neq \omega_{i}(\imath) \in M^{p_{i}(\imath),q_{i}(\imath)}\cap  I_{\infty,\imath}^{-1}(F^{p_{i}}M  +F^{p_{i-1}}M\otimes_{F,\imath} \C)$. In particular, $F_{\infty}\omega_{i}(\imath)$ and $\omega_{n+1-i}(\overline\imath)$ are both non-zero elements in $M^{q_{i}(\imath),p_{i}}(\overline\imath)$. We know that there exists a non-zero complex number $Q_{i}(M,\imath)$ such that 
$$F_{\infty}\omega_{i}(\imath)=Q_{i}(M,\imath) \omega_{n+1-i}(\overline\imath).$$

Let the embedding of $E$ vary. We get an element $Q_{i}(M,\imath)\in (E\otimes \C)^{\times}$.

\begin{df}
For $1\leq j\leq n$, we define the \textbf{local arithmetic motivic periods} \begin{equation}\label{def Qleq}
Q^{(j)}(M,\imath):=Q_{1}(M,\imath)Q_{2}(M,\imath)\cdots Q_{j}(M,\imath)\delta(M,\imath)(2\pi i)^{n(n-1)/2}
\end{equation} and $Q^{(0)}(M,\imath)=\delta(M,\imath)(2\pi i)^{n(n-1)/2}$.
\end{df}

One of the main results of \cite{harrislin} is to calculate $c^{\pm}(M,\imath)$ explicitly in terms of $Q^{(j)}(M,\imath)$, $0\leq j\leq n$. Moreover, let $M'$ be another pure regular motive over $F$ with coefficients in $E$ of rank $n'$. We assume that $M\otimes M'$ has no middle class. In the \textit{loc.cit} we also calculate $c^{\pm}(M\otimes M',\imath)$ explicitly in terms of $Q^{(j)}(M,\imath)$, $0\leq j\leq n$, and  $Q^{(k)}(M',\imath)$, $0\leq k\leq n'$. \\

We wish to prove Deligne's conjecture for tensor products of motives attached to representations as in section \ref{sectionaap}. In other words, we want to relate critical values of Rankin-Selberg $L$-functions with the arithmetic motivic periods defined above.\\

The main proof includes two steps. The first step is to relate critical $L$-values with arithmetic automorphic periods. The second step is to relate automorphic periods with motivic periods. These are the main purposes of \cite{GHLR26} and  \cite{GHL25}, respectively.\\

The present paper provides a preliminary step toward these results. Without it, the above arguments would apply only over imaginary quadratic fields. Indeed, there is no natural notion of the arithmetic global periods on the motivic side, nor a natural notion of local periods on the automorphic side. The present paper provides a bridge between the two.\\

More precisely, let $\Pi$ (resp. $\Pi'$) be a conjugate self-dual cohomological cuspidal representation of $\operatorname{GL}_{n}(\AF)$  (resp. $\operatorname{GL}_{n'}(\AF)$) as in section \ref{sectionaap}. 

 In \cite{GHL25}, we construct a motive $M$ (resp. $M'$) attached to $\Pi$ (resp. $\Pi'$) by looking at the unitary Shimura varieties of signature $(n-1,1)$ (resp. $(n'-1,1)$) at one archimedean place, and $(n,0)$ (resp. $(n',0)$) at all the other archimedean places. To prove Deligne conjecture, namely, to relate critical values of
  $$L(s,\Pi\times \Pi')=L(s+\frac{n+n'-2}{2},Res_{F/\Q}(M\otimes M'))$$
  with the arithmetic motivic periods $Q^{(j)}(M,\imath)$, $0\leq j\leq n$, and  $Q^{(k)}(M',\imath)$, $0\leq k\leq n'$, one only needs:\\
 \begin{itemize}
 \item To relate $L(s,\Pi\times \Pi')$ with local arithmetic automorphic periods $P^{(j)}(\Pi,\imath)$, $0\leq j\leq n$, and  $P^{(k)}(\Pi',\imath)$, $0\leq k\leq n'$; and this is the main result of \cite{GHLR26}; 
 \item To relate the local arithmetic automorphic periods and the local arithmetic motivic periods, namely, to prove
 $$P^{(j)}(\Pi,\imath)\sim_{E\otimes F^{\mathrm{Gal}}} Q_{1}(M,\imath)Q_{2}(M,\imath)\cdots Q_{j}(M,\imath)\delta(M,\imath)(2\pi i)^{n(n-1)/2};$$
for a fixed normalization of the local periods. This is the main result of \cite{GHL25} provided sufficient regularity condition. We remark that in the current version of \cite{GHL25} there is also a conjecture on the archimedean zeta integral (Conj. $4.16$). This conjecture is proved by work of F. Januszewski (\cite{Jan26}) and work of Hang Xue (\cite{Xue26}). This explains why the result of \cite{GHL25} is also called \textit{factorization of periods}, although that factorization is completely different in nature from the one studied in the present paper.\\
 \end{itemize}

\footnotesize
{\sc Jie Lin: Universit\"{a}t Duisburg-Essen, Fakult\"{a}t f\"{u}r Mathematik,
Mathematikcarr\'{e}e, Thea-Leymann-Stra\ss{}e 9, 45127 Essen}
\\ {\it E-mail address:} {\tt jie.lin@uni-due.de}

\bibliography{bibfile}
\bibliographystyle{alpha}

\end{document}